\documentclass[11pt,reqno]{amsart}
\usepackage[T1]{fontenc}
\usepackage{newpxtext,newpxmath}
\usepackage{microtype}
\usepackage{mathtools}
\usepackage{hyperref}
\hypersetup{hidelinks,pdftitle={Brody hyperbolicity and genus-zero isoperimetric inequalities},pdfkeywords={Brody hyperbolicity, semicalibrations, integral currents, isoperimetric inequalities, polar sets}}
\usepackage[letterpaper,textwidth=6.18in,textheight=9.16in,top=0.96in,hmarginratio=1:1]{geometry}
\makeatletter
\def\section{\@startsection{section}{1}{\z@}{-\linespacing\@plus-\linespacing}{.5\linespacing}{\normalfont\large\bfseries\raggedright}}
\def\subsection{\@startsection{subsection}{2}{\z@}{-.7\linespacing\@plus-.5\linespacing}{.35\linespacing}{\normalfont\bfseries\raggedright}}
\def\@secnumfont{\bfseries}
\makeatother
\numberwithin{equation}{section}
\newtheorem{theorem}{Theorem}[section]
\newtheorem{proposition}[theorem]{Proposition}
\newtheorem{lemma}[theorem]{Lemma}
\newtheorem{corollary}[theorem]{Corollary}
\newtheorem{mainthm}{Theorem}

\theoremstyle{definition}

\newtheorem{example}[theorem]{Example}
\theoremstyle{remark}
\newtheorem{remark}[theorem]{Remark}
\newcommand{\C}{\mathbb C}
\newcommand{\R}{\mathbb R}
\newcommand{\D}{\mathbb D}
\newcommand{\CP}{\mathbb {CP}}
\newcommand{\E}{\mathcal E}
\newcommand{\Def}{\mathcal D}
\newcommand{\M}{\mathbf M}
\newcommand{\eps}{\varepsilon}

\newcommand{\length}{L}
\newcommand{\Hol}{\operatorname{Hol}}
\newcommand{\dist}{\operatorname{dist}}

\newcommand{\caplog}{\operatorname{cap}}
\newcommand{\comass}{\mathrm{comass}}
\newcommand{\loc}{\mathrm{loc}}
\newcommand{\Id}{\operatorname{Id}}
\newcommand{\dd}{\,\mathrm d}
\newcommand{\dA}{\,\mathrm dA}
\newcommand{\ds}{\,\mathrm ds}

\newcommand{\Htwo}{\mathcal H^2}

\allowdisplaybreaks[2]
\title[Brody hyperbolicity and genus-zero isoperimetry]{Brody hyperbolicity and genus-zero isoperimetric inequalities}
\author[Q. Liu]{Qunhuan Liu}
\address{School of Mathematical Sciences, University of Chinese Academy of Sciences, Beijing 100049, P. R. China}
\email{liuqunhuan23@mails.ucas.ac.cn}
\author[Y. Yang]{Yizhe Yang}
\address{School of Mathematical Sciences, University of Chinese Academy of Sciences, Beijing 100049, P. R. China}
\email{yangyizhe24@mails.ucas.ac.cn}
\author[Z. You]{Zhanpeng You}
\address{School of Mathematical Sciences, University of Chinese Academy of Sciences, Beijing 100049, P. R. China}
\email{youzhanpeng23@mails.ucas.ac.cn}
\hypersetup{pdfauthor={Qunhuan Liu; Yizhe Yang; Zhanpeng You}}
\date{}
\begin{document}
\begin{abstract}
We prove a coercivity theorem for smooth two-forms of comass at most one on compact Riemannian manifolds: the absence of nonconstant zero-defect planes is equivalent to a linear area--defect--boundary inequality for arbitrary genus-zero maps. The proof combines weak closure of the zero-defect equation with a superlinear estimate for the energy-loss measure obtained from the Federer--Fleming isoperimetric inequality. In particular, sequences of locally bounded energy and vanishing integrated defect are strongly compact in $W^{1,2}$ away from isolated concentration points, without any critical-point equation. For compact subsets of reduced Hermitian complex spaces, coercivity gives a characterization of Brody hyperbolicity by a linear area--boundary inequality independent of the number of boundary components. We deduce a cluster-set criterion for polar removability and prove pluripolar extension into compact Kobayashi-hyperbolic complex spaces, including preservation of locally uniform convergence. In almost complex geometry, the same inequality yields a subexponential symplectic embedding criterion for entire curves, which applies to compact nilmanifolds with left-invariant symplectic forms on their universal covers.
\end{abstract}
\maketitle

\section{Introduction}

Brody's theorem \cite{Brody,Kobayashi} identifies hyperbolicity of compact complex manifolds with the absence of nonconstant entire curves. Duval \cite{Duval} gives an equivalent linear isoperimetric inequality for holomorphic discs. For a general compact bordered Riemann surface $\Sigma$ mapping holomorphically to a compact hyperbolic Hermitian manifold, Saleur \cite[Th\'eor\`eme 2]{Saleur}, using length--area estimates and the work of Kleiner, obtains an alternative between an area bound in terms of $\max(0,-\chi(\Sigma))$ and one in terms of boundary length. For genus zero with $b$ boundary components, $\chi(\Sigma)=2-b$. Thus this result does not give a uniform linear area--boundary inequality as the number of holes increases. Such an inequality is needed, for example, in exhausting the complement of an arbitrary polar set. The genus-zero restriction cannot be dropped: removing a small disc from a compact hyperbolic Riemann surface leaves an inclusion map of area bounded below and boundary length tending to zero.

The point of this paper is that a stronger statement holds at the level of semicalibrations. The absence of entire planes satisfying a calibration equality forces a quantitative inequality for arbitrary genus-zero maps, with an error measured by their integrated deviation from that equality. This perspective leads to both a local version of the isoperimetric characterization and applications to extension problems and symplectic non-hyperbolicity.

Let $(Q,h)$ be a compact smooth Riemannian manifold without boundary, and let $\beta$ be a semicalibration, that is, a smooth real two-form of comass at most one (see Section~\ref{sec:geometry}). We do not assume that $\beta$ is closed. For a smooth map $u$ from an oriented Riemann surface with a metric in its conformal class, set
\[
 \E(u)=\frac12\int |du|^2\dd V,\qquad
 A(u)=\int J_2(du)\dd V,\qquad W_\beta(u)=\int u^*\beta .
\]
Here $J_2(du)$ denotes the two-dimensional Jacobian. The energy defect and the area defect are
\begin{equation}\label{eq:defects}
 \Def_\beta(u)=\frac{\E(u)-W_\beta(u)}2,
 \qquad \Delta_\beta(u)=A(u)-W_\beta(u).
\end{equation}
Both are nonnegative, since $|W_\beta(u)|\le A(u)\le\E(u)$. The identity
\begin{equation}\label{eq:splitdefect}
 2\Def_\beta(u)=\E(u)-A(u)+\Delta_\beta(u)
\end{equation}
separates the failure of conformality from the failure of calibration. A map on a noncompact source has zero defect if its energy defect vanishes on every relatively compact subdomain. We write $W$ and $\Def$ when the form is fixed.

\begin{mainthm}\label{thm:A}
Let $(Q,h)$ and $\beta$ be as above. Consider the following conditions.
\begin{enumerate}
\item[(i)] Every $C^1$ zero-defect map $\C\to Q$ is constant.
\item[(ii)] There is a constant $C_*>0$ such that every smooth map $F:S^2\to Q$ satisfies $\E(F)\le C_*\Def(F)$, with respect to the standard conformal structure on $S^2$.
\item[(iii)] There is a number $q\in[0,1)$ such that every smooth sphere map satisfies $W(F)\le q A(F)$.
\item[(iv)] There are constants $C_0,C_1>0$ such that every smooth map $u:\Sigma\to Q$ from a compact oriented genus-zero surface satisfies
\[
 A(u)\le C_0\Delta_\beta(u)+C_1\length_h(u|_{\partial\Sigma}).
\]
\end{enumerate}
Then \textup{(i)} and \textup{(iv)} are equivalent, \textup{(ii)} and \textup{(iii)} are equivalent, and \textup{(i)} implies \textup{(ii)}. If $Q$ is simply connected, all four conditions are equivalent. In that case \textup{(iii)} implies the more precise estimate
\begin{equation}\label{eq:relative}
 (1-q)A(u)\le \Delta_\beta(u)+(1+q)C_{\rm fill}\length_h(u|_{\partial\Sigma}),
\end{equation}
where $C_{\rm fill}$ depends only on $(Q,h)$. Empty boundary is allowed, and the estimates hold for disconnected sources whose components have genus zero. The constants are independent of the number of boundary components.
\end{mainthm}

The key implication is (i)$\Rightarrow$(ii). A failure of sphere coercivity concerns arbitrary maps, with no pointwise distortion bound and no Euler--Lagrange equation. The analytic input is Theorem~\ref{thm:compactness}, which treats sequences of locally bounded energy and vanishing integrated defect. The first-order zero-defect equations are weakly closed under these assumptions. To control the loss of energy, we use the Euclidean isoperimetric inequality of Federer--Fleming: a two-dimensional integral cycle $T$ satisfies $|T(\widetilde\beta)|\le C\M(T)^{3/2}$ for a smooth ambient extension $\widetilde\beta$ of the semicalibration. By matching the boundary traces of the maps with those of their limit, we obtain the corresponding estimate
\[
 \eta(B)\le C\mu(B)^{3/2},
\]
where $\mu$ is the limiting energy measure and $\eta$ is its difference from the energy measure of the weak limit. The superlinear exponent excludes diffuse loss and gives a uniform lower bound for the masses of concentration atoms. Energy-normalized rescalings then exclude these atoms under (i). On long cylinders a second argument, selecting a subcylinder of small but positive energy with short boundary, prevents the accumulation of many small contributions. These two facts give the sphere estimate directly, without a variational regularization or a bubble-tree decomposition.

There are close connections with quasiregular curves. Pankka \cite{Pankka} introduced a class defined by a pointwise distortion inequality for a closed differential form. Ikonen--Pim \cite{IkonenPim} develop rescaling and normality criteria in the calibrated setting, including small-mass isoperimetric estimates. Pankka--Pim \cite[Theorem 1.1 and Section 3]{PankkaPim} obtain concentration and nodal resolution results for quasiregular curves, allowing a quasiregular exhaustion away from discrete exceptional sets in their intermediate compactness theory. The present hypotheses impose neither pointwise distortion nor such an exhaustion, and permit semicalibrations that are not closed and may vanish at some points. Our conclusion is accordingly different: strong $W^{1,2}$ convergence away from concentration points, not a locally uniform nodal resolution realizing all the lost energy. Indeed, even a sequence of vanishing total energy can fail to converge locally uniformly (Example~\ref{ex:rankone}). The estimate for $\eta$ is used here to obtain coercivity for arbitrary sphere maps, rather than normality for maps subject to a distortion inequality.

The area defect is also closely related to Cattalani's notion of coarse holomorphicity \cite[Definition 2.16, Section 5]{Coarse}. For an almost Hermitian fundamental form $\omega_J$ and a parametrized surface of positive area, $\Delta_{\omega_J}/A$ is the area-weighted mean of the K\"ahler defect $1-\omega_J(\vec T)$ of the oriented unit simple tangent bivector $\vec T$, with multiplicity on the source and the rank-deficient set contributing no area. Cattalani uses integral-current compactness and area bounds to study closed approximately holomorphic surfaces and taming classes. Here the estimates retain the parametrization: the energy defect includes the conformality error, and the conclusion controls arbitrary genus-zero maps by their area defect and boundary length using the absence of entire planes. The conclusion is a boundary estimate under an analytic rigidity hypothesis, rather than an estimate in terms of a homology class.

Filling the boundary components of a genus-zero surface transfers the sphere estimate to the relative one. A weighted semicalibration then localizes the result to compact subsets, including subsets of singular complex spaces.

Throughout, complex spaces are Hausdorff, second countable and reduced. Hermitian metrics on complex spaces are understood through smooth ambient Hermitian metrics in local analytic embeddings; $\omega_h$ denotes the associated fundamental form, understood in the same sense. Area and length are measured on the parameter surface, with multiplicity. A compact set $K\subset X$ is \emph{Brody hyperbolic} if every holomorphic map $g:\C\to X$ with image in $K$ is constant. For compact $X$, Brody hyperbolicity of $X$ is equivalent to Kobayashi hyperbolicity \cite[Theorem 3.6.3]{Kobayashi}.

\begin{mainthm}\label{thm:B}
Let $(X,h)$ be a compact reduced Hermitian complex space and $K\subset X$ a compact subset. Then $K$ is Brody hyperbolic if and only if there are an open neighborhood $V\supset K$ and a constant $C_V>0$ such that every map $f:\Sigma\to V$ from a compact genus-zero Riemann surface, holomorphic in its interior and smooth up to its boundary, satisfies
\begin{equation}\label{eq:holiso}
 \int_\Sigma f^*\omega_h\le C_V\length_h(f|_{\partial\Sigma}).
\end{equation}
The boundary may be empty. The constant is independent of the source and the number of boundary components; the estimate also holds for disconnected sources with genus-zero components.
\end{mainthm}

One application concerns removability of polar sets. For a compact polar set $E\Subset\D$ and a holomorphic map $f:\D\setminus E\to X$, write
\[
 K_E(f)=\bigcap_{\eps>0}\overline{f(U_\eps(E)\setminus E)},
 \qquad U_\eps(E)=\{z\in\D:\dist(z,E)<\eps\},
\]
with $K_\varnothing(f)=\varnothing$. Closures are taken in $X$.

\begin{mainthm}\label{thm:C}
Let $(X,h)$ be a compact reduced Hermitian complex space, $E\Subset\D$ a compact polar set, and $f:\D\setminus E\to X$ holomorphic. The following conditions are equivalent:
\begin{enumerate}
\item[(i)] $f$ has a unique holomorphic extension to $\D$;
\item[(ii)] $\int_{U\setminus E} f^*\omega_h<\infty$ for some open neighborhood $E\subset U\Subset\D$;
\item[(iii)] $K_E(f)$ is Brody hyperbolic.
\end{enumerate}
In particular, nonextendability is equivalent to the existence of a nonconstant holomorphic map $g:\C\to X$ whose image is contained in $K_E(f)$.
\end{mainthm}

Kwack \cite{Kwack} extended the big Picard theorem to hyperbolic targets, and Nishino--Suzuki \cite{NishinoSuzuki} studied entire curves in cluster sets at isolated essential singularities. For nonisolated singularities, Nishino and Suzuki obtained extension in the cases of compact hyperbolic Riemann surfaces and certain higher-dimensional targets, respectively (see \cite[Theorems 2.2.6--2.2.7]{Noguchi}). P\u aun--Sibony \cite[Corollary 6.2 in arXiv:1403.6596v5]{PaunSibony} proved polar removability under the additional condition $|\chi(t)|/A(t)\to0$ along their exhaustion. Theorem~\ref{thm:B} removes this condition. Theorem~\ref{thm:C} gives the cluster-set criterion even without global hyperbolicity, and in particular gives the area blow-up implication in Sibony's manuscript \cite[Question 6.11, p.~72]{Sibony}. Combined with the dimension reduction of Thai--Mai \cite[Theorem 4]{ThaiMai}, it gives the extension assertions of Noguchi \cite[Conjecture 2.2.8]{Noguchi} and P\u aun--Sibony \cite[Conjecture 2.1 in arXiv:1403.6596v5]{PaunSibony}, together with a convergence statement.

\begin{corollary}\label{cor:pluri}
Let $X$ be a compact Kobayashi-hyperbolic complex space, $M$ a complex manifold, and $E\subset M$ a relatively closed locally pluripolar set. Every holomorphic map $M\setminus E\to X$ extends uniquely to $M$. Moreover, restriction induces a homeomorphism
\[
 \Hol(M,X)\longrightarrow \Hol(M\setminus E,X)
\]
in the compact-open topology.
\end{corollary}

The almost complex version of the isoperimetric inequality also gives an obstruction to hyperbolicity. Bangert \cite{Bangert} proved existence of entire curves on standard symplectic tori for all tame almost complex structures. Cattalani \cite[Question 1]{Cattalani}, in the context of Ahlfors currents and relative filling, raised the analogous question for invariant symplectic forms on the Kodaira--Thurston manifold and asked more generally about symplectic nilmanifolds. Nguyen \cite{Nguyen} settled the Kodaira--Thurston case for invariant forms, obtained existence results for other classes of torus bundles, and formulated a conjecture for the $\mathrm{Nil}^4$ case. Our result addresses the invariant-form case of the nilmanifold question in arbitrary even dimension.

\begin{mainthm}\label{thm:D}
Let $G$ be a connected simply connected nilpotent Lie group of dimension $2n$, $n\ge1$, and $\Gamma\subset G$ a cocompact discrete subgroup. Suppose that the symplectic form $\omega$ on $X=\Gamma\backslash G$ lifts to a left-invariant form on $G$. Then every smooth almost complex structure $J$ on $X$ tamed by $\omega$ admits a nonconstant $J$-holomorphic map $\C\to X$.
\end{mainthm}

More generally, if exhaustion regions in the universal cover admit symplectic embeddings into standard balls with subexponentially growing radii, under a bounded-gradient exhaustion hypothesis (Proposition~\ref{prop:embeddingcriterion}), then there is an entire curve. This uses projective lines as in the symplectic compactification approach to Bangert's theorem (see also \cite{LiWu}), but compares the growth of the total area with the boundary lengths of possibly multiply connected sections. Polynomial symplectic coordinates on nilpotent Lie groups give the required subexponential growth. 

We first develop the geometric reductions behind Theorems~\ref{thm:A} and \ref{thm:B} in Section~\ref{sec:geometry}, using the sphere coercivity statement whose proof is deferred to Section~\ref{sec:rigidity}. This makes clear the role of the analytic estimates of Section~\ref{sec:compactness}. Section~\ref{sec:extension} treats polar and pluripolar extension, and Section~\ref{sec:symplectic} proves the symplectic existence criterion and Theorem~\ref{thm:D}.

\section{Semicalibrations and geometric reductions}\label{sec:geometry}

We first explain why the sphere gap is the essential input. Uniformization converts an energy inequality on spheres into an area inequality, and filling the boundary circles of a genus-zero source then transfers it to bordered surfaces. The only outstanding analytic assertion in these reductions is (i)$\Rightarrow$(ii) of Theorem~\ref{thm:A}, proved in Section~\ref{sec:rigidity}.

\subsection{Energy, area and boundary fillings}
For a real $k$-form $\gamma$ on a Riemannian manifold, its comass at a point is
\[
 \|\gamma_x\|_{\comass}=\sup\{ |\gamma_x(v_1,\ldots,v_k)|:
       \langle v_i,v_j\rangle=\delta_{ij}\}.
\]
The global comass is the supremum over the manifold. A two-form of comass at most one will be called a semicalibration. In positive conformal coordinates $(x,y)$ on a source surface, the energy density and area density are
\[
 e(u)=\tfrac12(|u_x|^2+|u_y|^2),\qquad a(u)=|u_x\wedge u_y|.
\]
These densities, multiplied by $dx\,dy$, are independent of the choice of positive conformal coordinates. The pointwise estimates
\begin{equation}\label{eq:comass}
 |\beta(u_x,u_y)|\le |u_x\wedge u_y|\le e(u)
\end{equation}
follow from the comass inequality and the arithmetic--geometric mean inequality. Equality in the second inequality holds precisely when $u_x,u_y$ are orthogonal and have equal norms (including the case where both are zero). Thus zero defect implies weak conformality and $u^*\beta=a(u)\,dx\,dy$. The density of $\Def$ is denoted by
\[
 d_\beta(u)=\tfrac12(e(u)-\beta(u_x,u_y)).
\]
For a subdomain $U$ we use $\E(u;U), A(u;U), W(u;U)$ and $\Def(u;U)$ for the corresponding restricted integrals. All these integrals are invariant under orientation-preserving conformal reparametrizations. Area and two-form integration in fact do not require a conformal structure on the source.

The distinction between area and energy is important when filling boundary circles: a filling can be controlled in area without control of its energy in a prescribed conformal structure. On a sphere, however, the conformal structure can be changed by reparametrization, so a sphere inequality for energy implies the corresponding one for area.

\begin{lemma}\label{lem:energyarea}
For $q\in[0,1)$, the estimates $W(F)\le q\E(F)$ and $W(F)\le q A(F)$ for all smooth sphere maps are equivalent.
\end{lemma}
\begin{proof}
The second estimate implies the first by $A\le\E$. Conversely, assume the first estimate for the round metric $g_0$ on $S^2$. For any smooth Riemannian metric $g$ on the oriented sphere, uniformization gives an orientation-preserving diffeomorphism $\phi$ such that $\phi^*g$ is conformal to $g_0$. Hence
\[
 W(F)=W(F\circ\phi)\le q\E_{g_0}(F\circ\phi)=q\E_g(F).
\]
For fixed $F$, choose $g_\eps=F^*h+\eps g_0$. If $s_1,s_2\ge0$ are the eigenvalues of $F^*h$ relative to $g_0$, the energy density with respect to $dV_{g_0}$ is
\[
 I_\eps=\tfrac12\left(\frac{s_1}{s_1+\eps}+\frac{s_2}{s_2+\eps}\right)
       \sqrt{(s_1+\eps)(s_2+\eps)}.
\]
This converges to $\sqrt{s_1s_2}$ even at points where $dF$ has rank less than two. To dominate it, note that
\[
 s_1\sqrt{\frac{s_2+\eps}{s_1+\eps}}
 \le\sqrt{s_1(s_2+\eps)}\le \frac{s_1+s_2+\eps}{2};
\]
the analogous estimate holds with indices reversed. Consequently $I_\eps\le(s_1+s_2+1)/2$ for $0<\eps\le1$. Dominated convergence gives $\E_{g_\eps}(F)\to A(F)$, proving the desired inequality.
\end{proof}

By $2\Def=\E-W$, condition (ii) of Theorem~\ref{thm:A} is equivalent to $W\le q\E$ for some $q<1$ (enlarge $C_*$ to be at least $2$ and set $q=1-2/C_*$). Lemma~\ref{lem:energyarea} proves (ii)$\Leftrightarrow$(iii).

\begin{lemma}\label{lem:fill}
If $(Q,h)$ is compact and simply connected, there is $C_{\rm fill}>0$ such that every smooth parametrized loop $\gamma:S^1\to Q$ bounds a Lipschitz disc $G:\overline\D\to Q$ with the prescribed boundary trace and
\[
 A(G)\le C_{\rm fill}\length_h(\gamma).
\]
\end{lemma}
\begin{proof}
We first recall the global filling estimate. For a rectifiable null-homotopic loop let its filling area be the infimum of parametrized areas of Lipschitz discs bounding it, allowing orientation-preserving reparametrization. By the comparison between the Riemannian filling function of a compact manifold and the Dehn function of its fundamental group \cite[Theorem 2.1.2 and Proposition 5.1.1]{Bridson}, this infimum is at most $C(1+\ell)$ for loops of length $\ell$ in $Q$. Indeed, the Dehn function of a finite presentation of the trivial group is at most linear: each generator is a fixed finite product of conjugates of relators and their inverses, so a word of length $m$ is such a product of at most $Nm$ factors for a fixed $N$. The comparison gives the asserted affine bound. Thus for $\ell\ge r_0>0$, a filling of area at most $C'(1+\ell)\le C''\ell$ exists.

For $0<\ell<r_0$ with $r_0$ sufficiently small, the loop is contained in a normal ball centered at $p=\gamma(1)$. Write $\xi(\theta)=\exp_p^{-1}(\gamma(e^{i\theta}))$ and take the geodesic cone
\[
 G_0(re^{i\theta})=\exp_p(r\xi(\theta)).
\]
Compactness gives uniform bounds for the differentials of the exponential maps and their inverses on these balls. Thus $|\xi|\le C\ell$, $|\xi'|\le C|\gamma'|$, and
\[
 |\partial_rG_0|\le C\ell,\qquad |\partial_\theta G_0|\le Cr|\gamma'|.
\]
The cone is Lipschitz, and integration of the wedge product of the two derivatives yields $A(G_0)\le C\ell^2$. This is bounded by a fixed multiple of $\ell$ on $(0,r_0)$.

For the filling of a longer loop, the exact boundary parametrization can be restored without increasing area. Both the given trace and the trace of the filling factor through the same arclength parametrization $\bar\gamma:\R/\ell\mathbb Z\to Q$. Their lifts $a,b:\R\to\R$ are nondecreasing and satisfy $a(s+1)=a(s)+\ell$, $b(s+1)=b(s)+\ell$. They are Lipschitz: for instance $b(t)-b(s)$ for $s<t$ equals the length of the corresponding segment of the Lipschitz trace. The homotopy
\[
 (\tau,e^{2\pi is})\longmapsto \bar\gamma((1-\tau)b(s)+\tau a(s))
\]
is Lipschitz and factors through a one-dimensional curve. Its two-dimensional Jacobian vanishes almost everywhere, so attaching this annulus costs no area. A constant loop bounds a constant disc. This proves the lemma.
\end{proof}

\begin{proof}[Proof of Theorem~\ref{thm:A}, (iii)$\Rightarrow$(iv) for simply connected $Q$]
Let $\Sigma$ be connected of genus zero. Attach a disc to each oriented boundary circle, with the opposite orientation, and choose the filling maps $G_i$ by Lemma~\ref{lem:fill}. The closed surface $\widehat\Sigma$ has Euler characteristic $2$ and is diffeomorphic to $S^2$. The glued map $F$ is Lipschitz, since the piecewise Lipschitz maps agree on the seams. Set $B=\sum_i A(G_i)$. By additivity and the comass bound,
\[
 B\le C_{\rm fill}\length_h(u|_{\partial\Sigma}),\quad
 A(F)=A(u)+B,\quad W(F)=W(u)+\sum_i W(G_i)\ge W(u)-B.
\]
The sphere inequality extends to Lipschitz maps by uniform and strong $W^{1,2}$ approximation, obtained by smoothing in an isometric Euclidean embedding and projecting back to $Q$. The projection is smooth on a tubular neighborhood and its derivative is the identity on tangent vectors along $Q$, so the approximation is strong in $W^{1,2}$. Both $A$ and $W$ are continuous under this convergence: the derivative minors converge in $L^1$ by Cauchy--Schwarz, and the coefficients of the extended two-form converge uniformly. Thus $W(F)\le qA(F)$ holds for the glued sphere, and we obtain
\[
 W(u)-B\le q(A(u)+B),
\]
which rearranges to \eqref{eq:relative}. The proof also covers empty boundary by taking $B=0$. For disconnected sources sum over components. In particular, \eqref{eq:splitdefect} implies the companion inequality
\begin{equation}\label{eq:relativeenergy}
 (1-q)\E(u)\le 2\Def(u)+(1+q)C_{\rm fill}\length_h(u|_{\partial\Sigma}).
\end{equation}
Indeed, add $(1-q)(\E-A)$ to \eqref{eq:relative} and use $(1-q)(\E-A)\le\E-A$.
\end{proof}

\subsection{Ambient semicalibrations and hyperbolicity}
Simple connectivity is needed for the preceding fillings, not for the eventual characterization of plane rigidity. We can always put the target in a simply connected ambient manifold, preserving its semicalibration and ensuring that no new nonconstant zero-defect maps occur outside the original target.

\begin{lemma}\label{lem:ambientSmooth}
For a compact Riemannian manifold $(Q,h)$ and a semicalibration $\beta$, there exist a smooth embedding $\iota:Q\hookrightarrow S^N$, $N\ge2$, a metric $\widehat h$ on $S^N$, and a semicalibration $\widehat\beta$ such that
\[
 \iota^*\widehat h=h,\quad \iota^*\widehat\beta=\beta,
 \qquad \|\widehat\beta_x\|_{\comass}<1\quad (x\notin\iota(Q)).
\]
\end{lemma}
\begin{proof}
Embed $Q$ in a Euclidean chart of a sphere by Whitney's theorem, and identify it with its image. In a tubular neighborhood, use the projection $\pi$ onto the zero section and normal coordinate $\nu$. A metric connection on the normal bundle gives a horizontal--vertical splitting. Endow the neighborhood with the metric which is $\pi^*h$ on horizontal vectors, the fiber metric on vertical vectors, and makes the two distributions orthogonal. It restricts to $h$ on $Q$, and $d\pi$ decreases lengths. In particular its exterior square decreases areas, so $\pi^*\beta$ has comass at most one. Extend the metric to the whole sphere by a convex combination with a background metric, retaining it on a smaller tubular neighborhood. Choose a smooth cutoff $\chi(|\nu|^2)$ supported in that smaller neighborhood, with $\chi(0)=1$ and $0\le\chi(s)<1$ for $s>0$. The form $\widehat\beta=\chi(|\nu|^2)\pi^*\beta$, extended by zero, has the required properties.
\end{proof}

\begin{lemma}\label{lem:weight}
Let $K'$ be a closed subset of a compact smooth Riemannian manifold $Q$ and $\beta_0$ a semicalibration. There is a smooth function $a:Q\to(0,1]$ with $a^{-1}(1)=K'$. For $\beta=a\beta_0$,
\begin{equation}\label{eq:weight}
 d_\beta(u)=(a\circ u)d_{\beta_0}(u)+\tfrac12(1-a\circ u)e(u).
\end{equation}
Every nonconstant $C^1$ zero-defect map for $\beta$ from a connected surface has image in $K'$ and is zero-defect for $\beta_0$. If $u$ is zero-defect for $\beta_0$ and $1-a\circ u\le\eps$, then $\Delta_\beta(u)\le\eps A(u)$.
\end{lemma}
\begin{proof}
Choose a countable collection of nonnegative smooth functions $\psi_j$ with support compactly contained in $Q\setminus K'$ and with positive sets covering $Q\setminus K'$. For a fixed smooth background metric let $\|\cdot\|_{C^k}$ denote the norm given by covariant derivatives up to order $k$. Set
\[
 c_j=\frac{2^{-j}}{1+\max_{0\le k\le j}\|\psi_j\|_{C^k}},
 \qquad \rho=\sum_{j=1}^\infty c_j\psi_j.
\]
For each fixed $k$, the tail converges in $C^k$, since its norm is bounded by the corresponding geometric series. Thus $\rho$ is globally smooth, including at $K'$, and its zero set is precisely $K'$. In the cases $K'=Q$ or $K'=\varnothing$ take $\rho=0$ or $1$, respectively. Put $a=e^{-\rho}$.

The identity \eqref{eq:weight} follows by inserting $\beta=a\beta_0$ into the definition of $d_\beta$. Both terms on the right are nonnegative. Where $u$ takes values outside $K'$, zero defect therefore implies $du=0$. If $u(z_0)=p\notin K'$, the fiber $u^{-1}(p)$ is closed by continuity and open by local constancy on the open set $u^{-1}(Q\setminus K')$. Connectedness makes $u$ constant. Thus a nonconstant zero-defect map lies in $K'$, where $a=1$ and the two defects coincide. Finally, for a zero-defect map of $\beta_0$,
\[
 \Delta_\beta(u)=\int (1-a\circ u)u^*\beta_0\le\eps A(u),
\]
by \eqref{eq:comass} and equality at zero defect.
\end{proof}

Assume (i) of Theorem~\ref{thm:A}. The ambient sphere of Lemma~\ref{lem:ambientSmooth} also satisfies (i): strict comass away from $\iota(Q)$ forces the derivative of a zero-defect map to vanish there, and the same open-and-closed fiber argument shows that a nonconstant map must lie entirely in $\iota(Q)$. Such a map would descend to a nonconstant zero-defect plane in $Q$. Once (i)$\Rightarrow$(ii) has been proved in Section~\ref{sec:rigidity}, we may apply (ii)$\Leftrightarrow$(iii) and the relative estimate to this simply connected ambient sphere. Restricting to maps with values in $\iota(Q)$ proves (iv) without any assumption on $\pi_1(Q)$.

For the converse, the following elementary length--area argument is useful both here and for complex spaces.

\begin{lemma}\label{lem:radial}
Let $\lambda:\C\to[0,\infty)$ be continuous and put
\[
 A(r)=\int_{|z|<r}\lambda^2\dA,\qquad L(r)=\int_{|z|=r}\lambda\ds.
\]
If $A(r)\le CL(r)$ for every $r>0$ and a fixed $C>0$, then $\lambda\equiv0$.
\end{lemma}
\begin{proof}
In polar coordinates, $A'(r)=\int_{|z|=r}\lambda^2\ds$. Cauchy--Schwarz gives $L(r)^2\le2\pi r A'(r)$, hence $A(r)^2\le2\pi C^2 r A'(r)$. If $A(r_0)>0$, monotonicity and integration for $R>r_0$ yield
\[
 \frac1{A(r_0)}-\frac1{A(R)}=\int_{r_0}^R\frac{A'(r)}{A(r)^2}\dd r
 \ge\frac1{2\pi C^2}\log\frac R{r_0}.
\]
This is impossible as $R\to\infty$. Thus $A\equiv0$ and continuity gives the conclusion.
\end{proof}

If (iv) holds and $u:\C\to Q$ is a $C^1$ zero-defect map, it is smooth by Lemma~\ref{lem:weakregularity} below. It is weakly conformal, with $u^*h=\lambda^2|dz|^2$ and $\Delta_\beta(u)=0$. Apply (iv) on discs and then Lemma~\ref{lem:radial}; the map is constant. This proves (iv)$\Rightarrow$(i).

\begin{remark}\label{rem:torus}
Without simple connectivity, (ii) need not imply (i). For the flat complex torus $\C/\Lambda$ with its standard area form, any sphere map lifts to $\C$, where the form is exact. Thus $W(F)=0$ for every sphere map, and (ii)--(iii) hold with $C_*=2$ and $q=0$. The covering map $\C\to\C/\Lambda$ is nevertheless a nonconstant zero-defect plane.
\end{remark}

For a singular complex space, there is in general no smooth tangent bundle on which to define a fundamental form. The following construction replaces it by an ambient metric and semicalibration that recover the given Hermitian metric along all holomorphic curves, including those meeting the singular locus.

\begin{lemma}\label{lem:ambientComplex}
Let $(X,h)$ be a compact reduced Hermitian complex space. There exist a compact simply connected smooth Riemannian manifold $(Q,h_Q)$, a topological embedding $\iota:X\hookrightarrow Q$, and a semicalibration $\beta_0$ on $Q$ with the following properties.
\begin{enumerate}
\item[(a)] For every holomorphic curve $f:\Sigma\to X$, the map $u=\iota\circ f$ is smooth, is zero-defect for $\beta_0$, and $u^*h_Q=f^*h$.
\item[(b)] If a $C^1$ map $u:\Sigma\to Q$ has image in $\iota(X)$ and is zero-defect for $\beta_0$, then $\iota^{-1}\circ u$ is holomorphic.
\end{enumerate}
\end{lemma}
\begin{proof}
Choose a finite cover by local analytic embeddings $j_a:U_a\hookrightarrow\Omega_a\subset\C^{n_a}$. Let $H_a$ be a smooth Hermitian metric on $\Omega_a$ inducing $h$ on $U_a$; shrink and refine the cover as necessary. Choose nonnegative smooth functions $\chi_a$ supported compactly in $U_a$ whose positive sets cover $X$ (smoothness is understood in the local analytic sense, as in \cite{Thai}). Define
\[
 \iota(x)=(\chi_a(x),\chi_a(x)j_a(x))_a\in\R^L,
 \qquad L=\sum_a(1+2n_a),
\]
with each block extended by zero off $U_a$. Equality of $\iota(x)$ and $\iota(y)$, using an index with $\chi_a(x)>0$, implies equality of the corresponding scalar coordinates and then $j_a(x)=j_a(y)$. Thus $x=y$. Compactness makes $\iota$ a topological embedding. Regard $\R^L$ as a chart in $Q=S^L$, adding coordinates if necessary so that $L\ge2$.

Fix a point at which $\chi_a>0$. In the coordinate $z=j_a(x)$, every block of $\iota$ extends smoothly to a neighborhood in $\C^{n_a}$: coordinate transitions on the analytic subsets extend locally as ambient holomorphic functions, and the cutoffs have smooth extensions. Write the local extension in coordinates $(t,w,y)$ of $\R^L$ as
\[
 z\longmapsto (\tau(z),\tau(z)z,Y(z)),\qquad \tau(z)>0.
\]
The smooth change of coordinates
\[
 z=w/t,\qquad \nu=(t-\tau(z),y-Y(z))
\]
has inverse $(z,\nu_0,\nu')\mapsto(\tau(z)+\nu_0,(\tau(z)+\nu_0)z,Y(z)+\nu')$. Thus locally the embedded space is exactly the set $\{\nu=0,\ z\in j_a(U_a)\}$ in these coordinates, after shrinking the neighborhood to exclude other parts of $\iota(X)$. The analytic subset need not be smooth; the surrounding coordinate submanifold $\nu=0$ is smooth.

On each such ambient chart $N_\alpha$ define
\[
 h_\alpha=z^*H_a+|d\nu|^2,\qquad \beta_\alpha=z^*\omega_{H_a},
 \qquad \omega_{H_a}(v,w)=H_a(iv,w),
\]
where $H_a$ in the last expression denotes its underlying real Riemannian metric. For vectors $V=(V_z,V_\nu)$ and $W=(W_z,W_\nu)$, completing the square gives
\begin{equation}\label{eq:localsquare}
 \tfrac12(|V|_{h_\alpha}^2+|W|_{h_\alpha}^2)\mp\beta_\alpha(V,W)
 =\tfrac12|W_z\mp iV_z|_{H_a}^2+\tfrac12(|V_\nu|^2+|W_\nu|^2).
\end{equation}
Both signs are nonnegative. In particular, $\beta_\alpha$ has comass at most one for $h_\alpha$. For a holomorphic curve in $X$, the normal coordinate vanishes and the complex coordinate satisfies the Cauchy--Riemann equations. Hence its ambient image is zero-defect and pulls $h_\alpha$ back to $f^*h$.

Choose a finite refinement of these neighborhoods and a smooth partition with functions $\eta_\alpha\ge0$ supported in $N_\alpha$, $\sum_\alpha\eta_\alpha\le1$, equal to one in sum on a neighborhood of $\iota(X)$. Put $\eta_0=1-\sum_\alpha\eta_\alpha$ and define
\[
 h_Q=\eta_0 h_0+\sum_\alpha\eta_\alpha h_\alpha,
 \qquad \beta_0=\sum_\alpha\eta_\alpha\beta_\alpha,
\]
where $h_0$ is a background metric. The tensor $h_Q$ is positive definite. By linearity of the energy density in the metric, \eqref{eq:localsquare} implies the pointwise inequalities $\tfrac12(|V|_{h_Q}^2+|W|_{h_Q}^2)\mp\beta_0(V,W)\ge0$, which on an orthonormal pair yield the comass bound. Along a holomorphic curve, all active local metrics have exactly the same pullback $f^*h$, all active local defects vanish, and $\eta_0=0$. Summing proves (a).

Conversely, for a zero-defect map into $\iota(X)$, the global defect is a sum of nonnegative local defects with weights $\eta_\alpha\circ u$. Near each source point choose an index of positive weight. The corresponding local defect must vanish. With $\nu\circ u=0$, \eqref{eq:localsquare} yields $(z\circ u)_y=i(z\circ u)_x$. Thus $z\circ u$ is holomorphic and takes values in the local analytic subset. This is exactly the definition of a holomorphic map to $X$, proving (b).
\end{proof}

\begin{proof}[Proof of Theorem~\ref{thm:B}, assuming Theorem~\ref{thm:A}]
The case $K=\varnothing$ is immediate. Suppose $K$ is Brody hyperbolic. Use Lemma~\ref{lem:ambientComplex} and localize $\beta_0$ to $K'=\iota(K)$ by Lemma~\ref{lem:weight}, writing $\beta_K=a\beta_0$. A nonconstant zero-defect plane for $\beta_K$ would lie in $\iota(K)$ and descend to a nonconstant holomorphic entire curve in $K$. Consequently Theorem~\ref{thm:A} applies to $(Q,h_Q,\beta_K)$, with $Q$ simply connected. Choose $0<\eps<1-q$ in \eqref{eq:relative} and take the open neighborhood
\[
 V=\{x\in X:1-a(\iota(x))<\eps\}.
\]
For a holomorphic curve $f:\Sigma\to V$ its image $u=\iota\circ f$ is zero-defect for $\beta_0$ and satisfies $\Delta_{\beta_K}(u)\le\eps A(u)$. Thus \eqref{eq:relative} gives
\[
 (1-q-\eps)A(u)\le (1+q)C_{\rm fill}\length_{h_Q}(u|_{\partial\Sigma}).
\]
Since $u^*h_Q=f^*h$, this is \eqref{eq:holiso} with $C_V=(1+q)C_{\rm fill}/(1-q-\eps)$. The same constant works regardless of the number of components.

Conversely, apply \eqref{eq:holiso} to the restriction of any entire curve $g$ with image in $K$ to each closed disc. Its pullback metric has the form $g^*h=\lambda^2|dz|^2$, with $\lambda\ge0$ continuous (and $\lambda^2$ smooth). The area and boundary length are precisely those in Lemma~\ref{lem:radial}, which gives $dg=0$ and hence constancy.
\end{proof}

\begin{corollary}\label{cor:almost}
Let $(Y,J,g)$ be a compact smooth almost Hermitian manifold. Every $J$-holomorphic map $\C\to Y$ is constant if and only if there exists $C>0$ such that every $J$-holomorphic map $u:\Sigma\to Y$ from a compact genus-zero Riemann surface, smooth up to the boundary, satisfies
\[
 A_g(u)\le C\length_g(u|_{\partial\Sigma}).
\]
The same constant works for any number of boundary circles and for disconnected sources with genus-zero components.
\end{corollary}
\begin{proof}
The fundamental form $\beta_J(v,w)=g(Jv,w)$ has comass at most one, since $J$ is orthogonal. In positive conformal coordinates,
\[
 d_{\beta_J}(u)=\tfrac14(|u_x|^2+|u_y|^2-2g(Ju_x,u_y))
             =\tfrac14|u_y-Ju_x|^2.
\]
Zero defect is therefore exactly the $J$-holomorphic equation. By Lemma~\ref{lem:weakregularity}, a $C^1$ zero-defect map is smooth. Apply the equivalence (i)$\Leftrightarrow$(iv) of Theorem~\ref{thm:A}, with $\Delta_{\beta_J}=0$ on $J$-holomorphic curves. For the converse direction use Lemma~\ref{lem:radial} on the weakly conformal entire map. No closedness or integrability is required.
\end{proof}

\section{Small-defect compactness}\label{sec:compactness}

Fix a compact Riemannian manifold $(Q,h)$ and a smooth semicalibration $\beta$. All constants in this section depend only on fixed ambient data. The approximating maps need not satisfy an elliptic equation. The argument separates weak closure of the zero-defect equation from the concentration of energy: regularity of the weak limit follows from the former and the small-energy estimate, while the latter is governed by integral cycles.

\subsection{Small-energy estimates and regularity}
By Nash's theorem, fix a smooth isometric embedding $Q\hookrightarrow\R^N$, with $N\ge3$. Using a tubular projection and a cutoff, extend $\beta$ to a compactly supported smooth two-form $\widetilde\beta$ on $\R^N$. Put $b_0=\|\widetilde\beta\|_{\comass}$ and $b_1=\|d\widetilde\beta\|_{\comass}$. For maps into Euclidean space use the same definitions of $W,\Def$ with $\widetilde\beta$ in place of $\beta$; the defect need not be nonnegative for such maps. For $Q$-valued Sobolev maps the weak derivatives are tangent to $Q$ almost everywhere, so \eqref{eq:comass} still holds.

We use the following standard notation from geometric measure theory \cite{FedererFleming,DeLellis}. The pushforward $v_\#[U]$ of the integration current of an oriented surface $U$ by a smooth or Lipschitz map is given by
\[
 v_\#[U](\gamma)=\int_U v^*\gamma .
\]
It is an integral two-current, with boundary $\partial(v_\#[U])=v_\#[\partial U]$ and mass $\M(v_\#[U])\le A(v;U)$. The mass of a current is the supremum of its action on compactly supported smooth forms of comass at most one. In particular,
\begin{equation}\label{eq:masspair}
 |T(\gamma)|\le\|\gamma\|_{\comass}\M(T).
\end{equation}
The inequality between the mass of the pushforward and the parameter area may be strict due to cancellation. A compactly supported integral current of zero boundary will be called an integral cycle.

\begin{example}\label{ex:rankone}
Vanishing integrated defect does not imply local uniform convergence. Indeed, take a smooth path $\gamma:[0,1]\to Q$ with distinct endpoints, and a smooth cutoff $\chi:\R\to[0,1]$ equal to zero on $(-\infty,0]$ and one on $[1,\infty)$. Define on $\D$ the maps
\[
 u_j(z)=\gamma\left(\chi\left(\frac{-\log|z|-j}{j}\right)\right),\qquad
 u_j(0)=\gamma(1).
\]
They are smooth and constant near zero and outside $\{|z|<e^{-j}\}$. Their derivatives have rank at most one, so $W(u_j)=0$. In the transition annulus $e^{-2j}<r<e^{-j}$ the radial derivative is bounded by $C/(jr)$. It follows that
\[
 \E(u_j)\le\frac{C}{j^2}\int_{e^{-2j}}^{e^{-j}}\frac{dr}{r}=O(j^{-1}),
 \qquad \Def(u_j)\to0.
\]
Nevertheless their values at zero remain separated from the pointwise limit away from zero. This is why the compactness result below is formulated in $W^{1,2}$ rather than in the uniform topology.
\end{example}

The following estimate replaces pointwise control of the image diameter by control of the mass of a closed current. Its exponent, strictly larger than one, is essential for excluding diffuse concentration.

\begin{lemma}\label{lem:cycle}
There is $c_0\ge1$ such that every compactly supported integral two-cycle $T$ in $\R^N$ satisfies
\begin{equation}\label{eq:cycle}
 |T(\widetilde\beta)|\le c_0\M(T)^{3/2}.
\end{equation}
\end{lemma}
\begin{proof}
The Euclidean Federer--Fleming isoperimetric inequality \cite[Corollary 6.3]{FedererFleming} (see also \cite[Theorem 2.13]{DeLellis}) gives an integral three-current $S$ with $\partial S=T$ and
\[
 \M(S)\le C_N\M(T)^{3/2}.
\]
By the definition of the boundary of a current, $T(\widetilde\beta)=S(d\widetilde\beta)$. Applying \eqref{eq:masspair} gives the result with $c_0=\max(1,C_N b_1)$. In particular, no support-diameter bound is required.
\end{proof}

\begin{proposition}\label{prop:smallenergy}
There exist $e_*>0$ and $c_1>0$ such that
\begin{equation}\label{eq:smallenergy}
 \E(v;U)\le e_*\quad\Longrightarrow\quad
 \E(v;U)\le4\Def(v;U)+c_1\length(v|_{\partial U})^2
\end{equation}
in each of the following cases:
\begin{enumerate}
\item[(a)] $U$ is a compact smooth oriented bordered Riemann surface and $v:U\to\R^N$ is smooth up to the boundary;
\item[(b)] $v\in W^{1,2}_{\loc}(\Omega;\R^N)$, with $\Omega\subset\R^2$ open, and $U=B_r(x)\Subset\Omega$ for almost every radius $r$ at a fixed center $x$, with boundary length defined by its $W^{1,2}$ circle trace.
\end{enumerate}
The constants are independent of the genus and number of boundary components, and empty boundary is allowed in (a).
\end{proposition}
\begin{proof}
First suppose $v$ is smooth. Denote its energy by $e$ and its total boundary length by $\ell$. For each boundary loop $\gamma_i$ of length $\ell_i$, parametrized with the induced orientation, choose $p_i\in\gamma_i(S^1)$ and define the Euclidean cone
\[
 F_i(re^{i\theta})=p_i+r(\gamma_i(e^{i\theta})-p_i),\quad 0\le r\le1.
\]
It is Lipschitz, with $\partial_r F_i=\gamma_i-p_i$ and $\partial_\theta F_i=r\gamma_i'$. The area formula and $|\gamma_i-p_i|\le\ell_i$ yield
\[
 A(F_i)\le\int_0^1\int_0^{2\pi} r\ell_i|\gamma_i'|\dd\theta\dd r
 =\frac12\ell_i^2.
\]
The pushforward current $C_i=(F_i)_\#[\D]$ has $\partial C_i=[\gamma_i]$. Hence $C=\sum_i C_i$ satisfies
\[
 \partial C=\partial(v_\#[U]),\qquad
 \M(C)\le B:=\frac12\sum_i\ell_i^2\le\frac12\ell^2.
\]
The difference $T=v_\#[U]-C$ is a compactly supported integral cycle, and $\M(T)\le e+B$. Lemma~\ref{lem:cycle} and the mass inequality give
\begin{equation}\label{eq:Wsmall}
 |W(v;U)|\le c_0(e+B)^{3/2}+b_0B
 \le c_0(e+\ell^2/2)^{3/2}+b_0\ell^2/2.
\end{equation}
If the boundary is empty, take $C=0$ and $B=0$.

Choose $\bar e>0$ with $c_0(3/2)^{3/2}\sqrt{\bar e}\le1/2$. If $e\le\bar e$ and $\ell^2\le e$, then the right side of \eqref{eq:Wsmall} is bounded by $e/2+b_0\ell^2/2$. If instead $\ell^2>e$, the direct estimate $|W|\le b_0 A\le b_0 e$ gives $|W|\le b_0\ell^2$. Thus in both cases $|W|\le e/2+C\ell^2$ with a uniform $C$. Since $e=2\Def+W$, we obtain $e\le4\Def+2C\ell^2$ whenever $e\le\bar e$.

We will use the continuity of energy and pullback integrals under strong $W^{1,2}$ convergence of Euclidean-valued maps. In fact the derivative minors $J_j^{ab}=\partial_x v_j^a\partial_y v_j^b-\partial_y v_j^a\partial_x v_j^b$ converge in $L^1$, by expanding differences of products and applying Cauchy--Schwarz. Writing $\widetilde\beta=\sum_{a<b}b_{ab}\dd y^a\wedge\dd y^b$, the difference of the corresponding pullback densities is a sum of terms
\[
 b_{ab}(v_j)(J_j^{ab}-J^{ab})+(b_{ab}(v_j)-b_{ab}(v))J^{ab}.
\]
The first terms converge to zero in $L^1$ by boundedness, and the second by dominated convergence along almost-everywhere convergent subsequences. The subsequence criterion yields convergence for the full sequence. The analogous energy convergence follows from $\||dv_j|^2-|dv|^2\|_1\le (\|dv_j\|_2+\|dv\|_2)\|dv_j-dv\|_2$. Thus energy, pullback and defect densities converge in $L^1$.

For the Sobolev case, on each disc $B_R(x)\Subset\Omega$ choose smooth Euclidean approximants with $\sum_j\|v_j-v\|_{W^{1,2}(B_R)}^2<\infty$. For $0<a<b<R$, polar coordinates give
\[
 \int_a^b\|(v_j-v)(x+re^{i\theta})\|_{W^{1,2}(S^1)}^2\dd r
 \le C_{a,b}\|v_j-v\|_{W^{1,2}(B_R)}^2.
\]
Summing and using Fubini shows strong $W^{1,2}(S^1)$ convergence of traces for almost every $r\in(a,b)$. Exhaust $(0,R)$ by countably many compact intervals. For such radii, boundary lengths converge, since their difference is bounded by $\sqrt{2\pi}\|\partial_\theta(v_j-v)\|_2$. Take $e_*=\bar e/2$ and $c_1=2C$. If $\E(v;B_r)\le e_*$, the approximants have energy at most $\bar e$ eventually, and the smooth estimate passes to the limit. A countable exhaustion of the admissible radii completes the proof.
\end{proof}

The small-energy estimate gives more than a compactness tool. For an exact zero-defect map it yields decay of the energy on discs. This decay will allow us to handle the quadratic right-hand side of the second-order equation even though the initial gradient belongs only to $L^2$.

\begin{lemma}\label{lem:weakregularity}
If $u\in W^{1,2}_{\loc}(\Omega;Q)$, where $\Omega\subset\R^2$ is open, and $\Def(u;U)=0$ for every relatively compact $U\subset\Omega$, then $u$ has a smooth zero-defect representative.
\end{lemma}
\begin{proof}
\emph{Energy decay.} Fix a compact set $K\Subset\Omega$ and choose $r_0>0$ so that $B_{2r_0}(x)\Subset\Omega$ and $\E(u;B_r(x))\le e_*$ for every $x\in K$, $r\le2r_0$. Such a uniform radius exists by absolute continuity of the integral of $|du|^2$ on a relatively compact neighborhood of $K$. Set $e_x(r)=\E(u;B_r(x))$. For almost every $r<r_0$, Proposition~\ref{prop:smallenergy} gives
\[
 e_x(r)\le c_1\length(u|_{\partial B_r(x)})^2
 \le2\pi c_1 r\int_{\partial B_r(x)}|du|^2\ds
 =4\pi c_1 r e_x'(r).
\]
Here $e_x$ is absolutely continuous by polar integration. Choose $0<\sigma<\min(1,(4\pi c_1)^{-1})$. Then
\[
 (r^{-\sigma}e_x(r))'=r^{-\sigma-1}(r e_x'(r)-\sigma e_x(r))\ge0
\]
almost everywhere. Integrating up to $r_0$ yields
\begin{equation}\label{eq:decay}
 \int_{B_r(x)}|du|^2\dA\le C_K r^\sigma,\qquad x\in K,\quad 0<r<r_0.
\end{equation}
The Morrey--Campanato criterion (or the Poincar\'e inequality on discs followed by a dyadic comparison of averages) gives a representative of $u$ in $C^{0,\sigma/2}_{\loc}$. Indeed, the squared oscillation about the average on $B_r$ is at most $Cr^2\int_{B_r}|du|^2\le Cr^{2+\sigma}$, which is the Campanato bound in dimension two. Since $Q$ is closed and $u$ is $Q$-valued almost everywhere, the continuous representative is $Q$-valued everywhere.

\emph{The equation.} Let $B$ be the skew-adjoint endomorphism of $TQ$ defined by $\beta(v,w)=h(Bv,w)$. Its operator norm is at most one: for any unit $v$, the vector $Bv$ is orthogonal to $v$, and the comass bound controls its length. For almost every point of the source,
\begin{equation}\label{eq:Bidentity}
 4d_\beta(u)=|u_y-B(u)u_x|^2+\langle(\Id+B(u)^2)u_x,u_x\rangle.
\end{equation}
Indeed, expansion of the square gives $|u_y|^2+|Bu_x|^2-2\beta(u_x,u_y)$, and $\langle B^2u_x,u_x\rangle=-|Bu_x|^2$. The operator $\Id+B^2$ is nonnegative. Since $d_\beta(u)=0$, both terms vanish, giving $u_y=B(u)u_x$ and $(\Id+B^2)u_x=0$. The latter follows from nonnegativity and the spectral decomposition of $\Id+B^2$. In particular,
\begin{equation}\label{eq:firstorder}
 u_y=B(u)u_x,\qquad u_x=-B(u)u_y.
\end{equation}
Extend $B$ to a smooth bounded matrix field on $\R^N$ with bounded derivatives by using the tubular projection, orthogonal tangent projection and a cutoff. From \eqref{eq:firstorder} we obtain distributionally
\begin{equation}\label{eq:quadraticPDE}
 \Delta u=\partial_y(B(u)u_x)-\partial_x(B(u)u_y)
 =DB(u)[u_y]u_x-DB(u)[u_x]u_y=:G,
 \qquad |G|\le C|du|^2.
\end{equation}
For the distributional identity, approximate $u$ strongly in $W^{1,2}_{\loc}$ by smooth Euclidean maps, taking an almost-everywhere convergent subsequence. The fluxes converge in $L^2_{\loc}$ by boundedness of $B$ and dominated convergence against the fixed gradient $du$. The quadratic products on the right converge in $L^1_{\loc}$: replace the two gradient factors successively using Cauchy--Schwarz, then use dominated convergence for the coefficient $DB$ against the fixed product of gradients. The mixed derivatives cancel for the smooth approximants, hence also in the limit.

\emph{Improved integrability.} The right-hand side of \eqref{eq:quadraticPDE} is initially only in $L^1$; a direct elliptic bootstrap would therefore be at the critical exponent. Instead, let $K$ now be a closed disc compactly contained in $\Omega$ and extend $g=|G|\mathbf1_K$ by zero to $\R^2$. By \eqref{eq:decay} on a slightly larger disc, there is $M>0$ such that
\begin{equation}\label{eq:morreyG}
 \int_{B_r(y)}g\dA\le Mr^\sigma\qquad(y\in\R^2,\ r>0).
\end{equation}
For small balls intersecting $K$, apply \eqref{eq:decay} to a ball of radius $2r$ centered at a point of $K$ in the original ball; for larger radii increase $M$ using the finite total mass.

Let $\mathcal Mg$ denote the Hardy--Littlewood maximal function of $g$ on $\R^2$, and put $I_1g(y)=\int_{\R^2}|y-z|^{-1}g(z)\dd z$. For any $\rho>0$, the annuli $2^{-k-1}\rho<|z-y|\le2^{-k}\rho$ give
\begin{align*}
 \int_{|z-y|\le\rho}\frac{g(z)}{|y-z|}\dd z
 &\le\sum_{k\ge0}\frac{2^{k+1}}\rho\int_{B_{2^{-k}\rho}(y)}g\dA\\
 &\le C\rho\mathcal Mg(y)\sum_{k\ge0}2^{-k}
 \le C\rho\mathcal Mg(y).
\end{align*}
On the complementary annuli $2^k\rho<|z-y|\le2^{k+1}\rho$, \eqref{eq:morreyG} gives
\[
 \int_{|z-y|>\rho}\frac{g(z)}{|y-z|}\dd z
 \le\sum_{k\ge0}\frac{M(2^{k+1}\rho)^\sigma}{2^k\rho}
 \le C_\sigma M\rho^{\sigma-1},
\]
since $\sigma<1$. Balancing the two bounds by choosing $\rho=(M/\mathcal Mg(y))^{1/(2-\sigma)}$ yields
\begin{equation}\label{eq:hedberg}
 I_1g(y)\le C M^{1/(2-\sigma)}(\mathcal Mg(y))^{(1-\sigma)/(2-\sigma)}.
\end{equation}
If $\mathcal Mg(y)=0$, the result is immediate; points where it is infinite form a null set. The weak $(1,1)$ estimate for the maximal function \cite{Stein} therefore implies
\[
 |\{I_1g>t\}|\le C_{M,g}t^{-p_*},\qquad p_*=\frac{2-\sigma}{1-\sigma}>2.
\]
By the layer-cake formula, $I_1g\in L^p_{\loc}$ for every $p<p_*$. This is the standard near-field/far-field potential estimate of Hedberg type \cite{Hedberg}.

Let $\Phi(z)=(2\pi)^{-1}\log|z|$ and $w=\Phi*(G\mathbf1_K)$, componentwise. Then $\Delta w=G$ on $K^\circ$, and $|\nabla w|\le CI_1g$ in the weak sense (by the locally integrable derivative of $\Phi$). Weyl's lemma applied to $u-w$ gives a smooth harmonic function there. Thus $du\in L^p_{\loc}$ for some $2<p<\min(4,p_*)$.

\emph{Bootstrap.} With $du\in L^p$, the right side of \eqref{eq:quadraticPDE} is in $L^{p/2}$. The interior Laplace estimate gives $u\in W^{2,p/2}_{\loc}$; for $p<4$, planar Sobolev embedding improves the gradient exponent to $p_{\rm new}=2p/(4-p)$. The quantity $1/2-1/p$ doubles at every such step, since
\[
 \frac12-\frac1{p_{\rm new}}=2\left(\frac12-\frac1p\right).
\]
After finitely many iterations the exponent reaches or exceeds four. If it equals four, $u\in W^{2,2}_{\loc}$, so $du\in L^q_{\loc}$ for every finite $q$ in dimension two. In either case obtain some $p>4$. The next Laplace estimate gives $u\in W^{2,p/2}_{\loc}\subset C^{1,1-4/p}_{\loc}$. The right-hand side of \eqref{eq:quadraticPDE} is now locally H\"older continuous. Schauder estimates give $C^{2,\alpha}$ regularity, and repeated differentiation of the smooth equation gives smoothness (see \cite{Giaquinta,GT,Evans} for the standard local elliptic estimates). Finally the smooth defect vanishes everywhere by its almost-everywhere vanishing.
\end{proof}

\subsection{Compactness and concentration of energy}
The next theorem is the main analytic input of the paper. It gives a precise description of loss of energy without a critical-point equation. In particular, the loss is not assumed a priori to be supported on a set of isolated points.

\begin{theorem}\label{thm:compactness}
Let $u_j:\Omega\to Q$ be smooth maps on a planar open set. Suppose that for every $U\Subset\Omega$,
\[
 \sup_j\E(u_j;U)<\infty,\qquad \Def(u_j;U)\longrightarrow0.
\]
There is a subsequence, a smooth zero-defect map $u:\Omega\to Q$, a locally finite set $S\subset\Omega$, and numbers $m_p\ge\eps_c>0$ for $p\in S$ such that
\begin{align*}
 u_j&\rightharpoonup u &&\text{in }W^{1,2}_{\loc}(\Omega),\\
 \tfrac12|du_j|^2\dd x\dd y&\rightharpoonup\tfrac12|du|^2\dd x\dd y+\sum_{p\in S}m_p\delta_p,\\
 u_j&\longrightarrow u &&\text{strongly in }W^{1,2}_{\loc}(\Omega\setminus S).
\end{align*}
The constant $\eps_c$ depends only on the ambient data. If the total energies are uniformly bounded, then $S$ is finite. The result also holds locally on a fixed Riemann surface, and for maps defined on domains exhausting that surface.
\end{theorem}
\begin{proof}
\emph{Weak closure of the zero-defect equation.} Compactness of $Q$, weak Sobolev compactness and Rellich's theorem give, after diagonal extraction,
\[
 u_j\rightharpoonup u\ \text{in }W^{1,2}_{\loc},\qquad
 u_j\to u\ \text{in }L^2_{\loc}\ \text{and almost everywhere}.
\]
The limit is $Q$-valued almost everywhere and its weak derivatives are tangent to $Q$ by the chain rule for the tubular projection. Let $B$ be the skew-adjoint contraction associated with $\beta$, extended to the Euclidean ambient space as in Lemma~\ref{lem:weakregularity}. Expanding squares, using skew-adjointness and $\|B\|\le1$ along $Q$, gives
\begin{align*}
 |(u_j)_y-B(u_j)(u_j)_x|^2&\le4d_\beta(u_j),\\
 |(u_j)_x+B(u_j)(u_j)_y|^2&\le4d_\beta(u_j).
\end{align*}
Both residuals therefore tend to zero strongly in $L^2_{\loc}$. For every compactly supported smooth vector field $\varphi$ on the planar domain with values in $\R^N$, boundedness of $B$ and almost-everywhere convergence give $B(u_j)^*\varphi\to B(u)^*\varphi$ strongly in $L^2$. Consequently, for $i=x,y$,
\[
 \int\langle B(u_j)(u_j)_i,\varphi\rangle\dA
 =\int\langle (u_j)_i,B(u_j)^*\varphi\rangle\dA
 \longrightarrow\int\langle u_i,B(u)^*\varphi\rangle\dA.
\]
Passing to the limit in the residuals yields $u_y=B(u)u_x$ and $u_x=-B(u)u_y$ almost everywhere. Since $\|B(u)\|\le1$, these identities give $|u_x|=|u_y|$ and
\[
 \beta(u_x,u_y)=\langle B(u)u_x,u_y\rangle=|u_y|^2=e(u).
\]
Thus the weak limit has zero defect on the whole domain, and Lemma~\ref{lem:weakregularity} gives a smooth zero-defect representative. No information about the concentration set has been used so far.

Pass to a further subsequence so that the locally bounded energy measures $\mu_j=e(u_j)\dd x\dd y$ converge weakly locally to a nonnegative Radon measure $\mu$. Weak lower semicontinuity with nonnegative test functions gives
\begin{equation}\label{eq:domination}
 \mu\ge e(u)\dd x\dd y=u^*\beta.
\end{equation}
The measure $\mu_j-u_j^*\beta$ is nonnegative, with local mass tending to zero by hypothesis. Hence $u_j^*\beta\rightharpoonup\mu$. Define the energy-loss measure $\eta=\mu-e(u)\dd x\dd y=\mu-u^*\beta$; by \eqref{eq:domination}, $0\le\eta\le\mu$. We claim that
\begin{equation}\label{eq:loss}
 \eta(B_r(x))\le c_2\mu(B_r(x))^{3/2},\qquad B_r(x)\Subset\Omega,
 \quad c_2=2^{3/2}c_0.
\end{equation}

\emph{Boundary matching and the cycle estimate.} Fix $B_R(x)\Subset\Omega$. By strong local $L^2$ convergence take a further subsequence with $\sum_j\|u_j-u\|_{L^2(B_R)}^2<\infty$. For $0<a<b<R$, polar coordinates give
\[
 \int_a^b\|(u_j-u)(x+re^{i\theta})\|_{L^2(S^1)}^2\dd r
 \le C_{a,b}\|u_j-u\|_{L^2(B_R)}^2.
\]
Fubini and a countable exhaustion of $(0,R)$ imply convergence of the circle traces in $L^2(S^1)$ for almost every radius. In addition, put
\[
 F_j(r)=\int_0^{2\pi}|\partial_\theta u_j(x+re^{i\theta})|^2\dd\theta.
\]
The bound $\int_a^b F_j(r)\dd r\le b\int_{B_R}|du_j|^2\dA$ and Fatou's lemma give $\liminf_j F_j(r)<\infty$ for almost every $r$. Only countably many radii have $\mu(\partial B_r(x))>0$. Fix a radius satisfying these three conditions and pass to a further subsequence on which $F_j(r)$ is bounded. This does not change $u$ or $\mu$.

Write $w_j=(u_j-u)|_{\partial B_r(x)}$, using the angular parametrization. Since $u$ is now smooth, the $L^2(S^1)$ norm of $\partial_\theta w_j$ is bounded. The one-dimensional interpolation inequality
\begin{equation}\label{eq:traceinterp}
 \|w_j\|_{L^\infty(S^1)}^2\le C(\|w_j\|_2^2+\|w_j\|_2\|\partial_\theta w_j\|_2)
\end{equation}
therefore gives uniform convergence on this circle. The inequality follows by integrating the derivative of $|w_j|^2$ from a point at which it does not exceed its mean. Both circle lengths are bounded by Cauchy--Schwarz. Join their traces by the straight homotopy in $\R^N$,
\[
 H_j(t,\theta)=(1-t)u_j(x+re^{i\theta})+t u(x+re^{i\theta}),\qquad 0\le t\le1.
\]
Its area is bounded by the product of the distance between the traces and their lengths: indeed $\partial_t H_j=u-u_j$ and $\partial_\theta H_j=(1-t)\partial_\theta u_j+t\partial_\theta u$, giving
\begin{equation}\label{eq:homotopyarea}
 A(H_j)\le\tfrac12\|u_j-u\|_{L^\infty(\partial B_r)}
 \big(\length(u_j|_{\partial B_r})+\length(u|_{\partial B_r})\big)\longrightarrow0.
\end{equation}

Let $U_j=(u_j)_\#[B_r]$, $V=u_\#[B_r]$ and $C_j=(H_j)_\#([0,1]\times[S^1])$, oriented by $dt\wedge d\theta$. Since $\partial C_j=\partial V-\partial U_j$, the difference $T_j=U_j-V+C_j$ is a compactly supported integral two-cycle with
\[
 \M(T_j)\le\E(u_j;B_r)+\E(u;B_r)+A(H_j).
\]
Applying Lemma~\ref{lem:cycle} and the mass bound to $T_j$ and $C_j$, respectively, gives
\begin{multline*}
 \left|\int_{B_r}u_j^*\beta-\int_{B_r}u^*\beta\right|\\
 \le c_0\big(\E(u_j;B_r)+\E(u;B_r)+A(H_j)\big)^{3/2}+b_0 A(H_j).
\end{multline*}
Since $\mu(\partial B_r)=0$, we have $\E(u_j;B_r)\to\mu(B_r)$; vanishing defect gives $\int_{B_r}u_j^*\beta\to\mu(B_r)$. Taking the limit and using \eqref{eq:domination} and \eqref{eq:homotopyarea} yields
\[
 \eta(B_r)\le c_0(\mu(B_r)+\E(u;B_r))^{3/2}\le c_2\mu(B_r)^{3/2}.
\]
Approximation of an arbitrary admissible radius from below by good radii extends the estimate to every relatively compact disc by continuity from below. The auxiliary subsequence may depend on the radius and center, since the measures $\mu$ and $\eta$ were fixed beforehand.

\emph{Atomicity.} Since $\eta\ll\mu$, the differentiation theorem for Radon measures \cite{EvansGariepy} identifies $d\eta/d\mu$ almost everywhere with the limit of the ratios $\eta(B_r(x))/\mu(B_r(x))$. At a non-atomic point of $\mu$, \eqref{eq:loss} gives
\[
 \frac{\eta(B_r(x))}{\mu(B_r(x))}\le c_2\sqrt{\mu(B_r(x))}\longrightarrow0
\]
whenever the denominator is nonzero. Thus $\eta$ is supported, in the measure-theoretic sense, on the at most countable set $S=\{p:\mu(\{p\})>0\}$. Write $m_p=\mu(\{p\})$ there. Since $u^*\beta$ is absolutely continuous with respect to planar Lebesgue measure, $\eta(\{p\})=m_p$. Sending $r\downarrow0$ in \eqref{eq:loss} yields $m_p\le c_2m_p^{3/2}$, and hence
\begin{equation}\label{eq:concentrationthreshold}
 m_p\ge\eps_c:=c_2^{-2}.
\end{equation}
For each compact subset the number of such points is bounded by its $\mu$-mass divided by $\eps_c$. Thus $S$ is locally finite, and it is finite if the total energies are bounded.

\emph{Strong convergence.} Since $u$ is smooth and zero-defect, the preceding atomicity argument gives the claimed identity $\mu=e(u)\dd x\dd y+\sum_{p\in S}m_p\delta_p$.

For $K\Subset\Omega\setminus S$, choose a smooth compactly supported cutoff $\xi$ in $\Omega\setminus S$ equal to one near $K$. Weak convergence gives $\xi du_j\rightharpoonup\xi du$ in $L^2$, while
\[
 \|\xi du_j\|_2^2=2\int\xi^2\dd\mu_j\longrightarrow2\int\xi^2\dd\mu
 =\|\xi du\|_2^2.
\]
Weak convergence and convergence of the norm imply strong convergence in the Hilbert space $L^2$. Together with strong local $L^2$ convergence of the maps, this proves the last assertion. Conformal invariance allows the argument in charts on a Riemann surface; local limits agree by uniqueness of the $L^2$ limit. A countable exhaustion and diagonal extraction handle expanding domains.
\end{proof}

\begin{remark}\label{rem:epsilon}
If a relatively compact disc $B$ satisfies $\limsup_j\E(u_j;B)<\eps_c$, then no point of $B$ is a concentration point: the open-set inequality for weak convergence of measures gives $\mu(B)\le\liminf_j\mu_j(B)<\eps_c$. We will use this observation on energy-normalized rescalings.
\end{remark}

\section{From plane rigidity to sphere coercivity}\label{sec:rigidity}

We now prove the remaining implication of Theorem~\ref{thm:A}. Throughout this section assume
\begin{equation}\label{eq:R}
 \text{every $C^1$ zero-defect map $\C\to Q$ is constant.}
\end{equation}
By Lemma~\ref{lem:weakregularity} this applies also to weak zero-defect maps. It excludes nonconstant zero-defect maps from the sphere and the infinite flat cylinder, by restriction to an affine chart in the first case and by lifting to the universal conformal cover in the second.

\subsection{Rescaling and uniform annular bounds}
The local compactness theorem assumes an a priori energy bound. Under \eqref{eq:R}, small defect itself gives such a bound on interior compact subsets. The rescaling in the following proof selects a prescribed energy, rather than a prescribed derivative, because the approximating maps are arbitrary smooth maps.

\begin{lemma}\label{lem:localcompact}
Let $u_j:D_2\to Q$ be smooth, where $D_r=\{z:|z|<r\}$, and suppose $\Def(u_j;D_2)\to0$. Under \eqref{eq:R}, for every $0<a<\eps_c$ there are $r_0>0$ and $j_0$ such that
\begin{equation}\label{eq:localnonconcentration}
 \E(u_j;B_{r_0}(x))<a\qquad(x\in D_1,\ j\ge j_0).
\end{equation}
In particular, a subsequence converges strongly in $W^{1,2}_{\loc}(D_1)$ to a smooth zero-defect map.
\end{lemma}
\begin{proof}
Suppose \eqref{eq:localnonconcentration} fails for a fixed $a\in(0,\eps_c)$. After passing to a subsequence there are $x_j\in D_1$ and $s_j\downarrow0$ with $\E(u_j;B_{s_j}(x_j))\ge a$. A rescaling around these particular centers need not control the energy on larger discs, so we choose a maximal-energy normalization. For $x\in\overline D_{3/2}$ set $d(x)=3/2-|x|$ and define, for $0\le t\le1/2$,
\[
 m_j(t)=\max_{x\in\overline D_{3/2}}\E(u_j;B_{td(x)}(x)),
\]
where a radius-zero disc has zero energy. The discs lie in $\overline D_{3/2}\subset D_2$. Smoothness of the energy density implies continuity in center and radius, so $m_j$ is continuous and nondecreasing, with $m_j(0)=0$. Since $d(x_j)\ge1/2$, we have $m_j(2s_j)\ge a$ for all large $j$. Choose $t_j\in(0,2s_j]$ with $m_j(t_j)=a$, and a maximizing center $z_j\in D_{3/2}$. Put
\[
 r_j=t_j d(z_j),\qquad v_j(z)=u_j(z_j+r_jz).
\]
Then $r_j\to0$, the domains of $v_j$ exhaust $\C$, and by conformal invariance
\begin{equation}\label{eq:normalizedenergy}
 \E(v_j;D_1)=a.
\end{equation}

Fix $R>0$. For $|y|\le R$ put $w=z_j+r_j y$. The function $d$ is 1-Lipschitz, and for large $j$,
\[
 d(w)\ge d(z_j)-r_j|y|\ge d(z_j)(1-t_jR)\ge\tfrac12d(z_j)>0.
\]
Thus $w\in D_{3/2}$ and $t_j d(w)\ge r_j/2$. By maximality,
\begin{equation}\label{eq:rescaledbound}
 \E(v_j;B_{1/4}(y))=\E(u_j;B_{r_j/4}(w))
 \le\E(u_j;B_{t_jd(w)}(w))\le a.
\end{equation}
Finite coverings by discs of radius $1/4$ give locally uniform energy bounds on the expanding domains. On every fixed relatively compact set the defect tends to zero, since it is nonnegative and is bounded by $\Def(u_j;D_2)$. Theorem~\ref{thm:compactness} therefore yields a weak zero-defect limit $v$ on $\C$ and a locally finite concentration set. In fact that set is empty: \eqref{eq:rescaledbound} implies $\mu(B_{1/4}(y))\le a<\eps_c$ for the limiting energy measure, excluding an atom at any $y$. Thus $v_j\to v$ strongly in $W^{1,2}_{\loc}(\C)$. By \eqref{eq:normalizedenergy}, $\E(v;D_1)=a>0$, so the smooth zero-defect limit is nonconstant. This contradicts \eqref{eq:R} and proves \eqref{eq:localnonconcentration}.

For the original sequence, a finite covering of $D_1$ by discs of radius $r_0/2$ centered in $D_1$ gives a uniform energy bound on $D_1$ (decrease $r_0$ if necessary to keep the discs within $D_2$). Theorem~\ref{thm:compactness} applies, and \eqref{eq:localnonconcentration} excludes all concentration atoms in $D_1$. We obtain the asserted strong convergence. The argument applies in conformal charts on a fixed surface, with a common subsequence on any countable collection of interior charts.
\end{proof}

A bound on the energy of each small disc does not immediately give a bound on the total energy of a long cylinder. The next argument prevents energy from accumulating along an arbitrarily large number of strips, each of which has small energy. Its essential step is to select a subcylinder of energy bounded above by the threshold of Proposition~\ref{prop:smallenergy}, but bounded below away from zero, whose boundary has small length.

\begin{lemma}\label{lem:cylinder}
Assume \eqref{eq:R} and fix $h_0>0$. There are $\delta,C>0$ such that for every $a<b$ and every smooth map $u:(a-h_0,b+h_0)\times S^1\to Q$,
\begin{equation}\label{eq:cylinder}
 \Def(u;(a-h_0,b+h_0)\times S^1)<\delta
 \quad\Longrightarrow\quad
 \E(u;[a,b]\times S^1)\le C.
\end{equation}
Here $S^1=\R/2\pi\mathbb Z$ and the conformal metric is the flat cylinder metric. In particular the constants are independent of $b-a$.
\end{lemma}
\begin{proof}
If the assertion fails, choose $u_j:(a_j-h_0,b_j+h_0)\times S^1\to Q$ with
\[
 \Def(u_j;(a_j-h_0,b_j+h_0)\times S^1)\longrightarrow0,
 \qquad\E(u_j;[a_j,b_j]\times S^1)\longrightarrow\infty.
\]
We establish three consequences.

\emph{Uniform bounds on fixed-width strips.} For every $H>0$ there is $M_H$ such that
\begin{equation}\label{eq:stripbound}
 \E(u_j;I\times S^1)\le M_H\quad\text{for every }I\subset[a_j,b_j],\quad |I|\le H.
\end{equation}
Choose $r<\min(h_0/4,1/4)$. A strip of width at most $H$ is covered by at most $N(H,h_0)$ flat coordinate discs of radius $r$ centered in the inner cylinder, whose doubled discs lie in the enlarged cylinder. If \eqref{eq:stripbound} failed, a subsequence would contain such discs of radius $r$ with energy tending to infinity. Translate and scale each doubled disc to $D_2$. The defect tends to zero, so Lemma~\ref{lem:localcompact} gives a uniform small-energy radius on $D_1$; a finite covering gives a uniform bound on the energy of the inner disc, a contradiction. Enlarge $M_H$ for any finitely many initial indices.

\emph{Small energy in the middle.} For every $\tau>0$ there exist $H_\tau>0$ and $j_\tau$ such that
\begin{equation}\label{eq:stripvanish}
 \E(u_j;[s,s+1]\times S^1)<\tau
 \quad\text{if }j\ge j_\tau,\quad [s,s+1]\subset[a_j+H_\tau,b_j-H_\tau].
\end{equation}
Otherwise choose a subsequence of unit strips whose distances to both ends tend to infinity and whose energies are at least $\tau$. Translate their left ends to zero. The translated maps are defined on domains exhausting $\R\times S^1$. By \eqref{eq:stripbound}, their energies are bounded on every fixed compact subcylinder; their defects vanish locally. Theorem~\ref{thm:compactness}, with Lemma~\ref{lem:localcompact} in coordinate discs to exclude concentration, gives strong local $W^{1,2}$ convergence to a smooth zero-defect map $v$ on the infinite cylinder. In particular $\E(v;[0,1]\times S^1)\ge\tau$. The lift of $v$ to $\C$ is a nonconstant zero-defect plane, contrary to \eqref{eq:R}.

\emph{Selection of a subcylinder.} Fix $\tau>0$ so small that $2\tau<e_*/4$ and $16\pi c_1\tau<e_*/8$, where $e_*,c_1$ come from Proposition~\ref{prop:smallenergy}. By \eqref{eq:stripbound}, the cylinder lengths must tend to infinity. Remove the end strips of width $H_\tau+2$, and partition the remaining cylinder into complete unit strips, ignoring a final strip of width less than one. The energy of the discarded strips is bounded by \eqref{eq:stripbound}. Hence the total energy of the complete unit strips tends to infinity, although each strip has energy less than $\tau$ by \eqref{eq:stripvanish}.

In each complete unit interval $I_{j,k}$ choose an interior point $t_{j,k}$ with
\[
 \int_{S^1}|(u_j)_\theta(t_{j,k},\theta)|^2\dd\theta\le2\tau.
\]
This is possible because the integral of the left-hand side over the unit interval is less than $2\tau$. The corresponding circle has image length $\ell_{j,k}$ satisfying
\begin{equation}\label{eq:shortcircle}
 \ell_{j,k}^2\le2\pi\int_{S^1}|(u_j)_\theta(t_{j,k},\theta)|^2\dd\theta\le4\pi\tau.
\end{equation}
The energy between consecutive selected circles is less than $2\tau$, as this region lies in two adjacent strips. At most $2\tau$ is lost in the portions beyond the first and last chosen circles. Starting at the first circle and adding successive pieces, choose the first index $k_j$ at which the accumulated energy is at least $e_*/4$. Such an index exists for all large $j$ because the accumulated total tends to infinity. The subcylinder $P_j=[t_{j,1},t_{j,k_j}]\times S^1$ then satisfies
\[
 \frac{e_*}4\le\E(u_j;P_j)<\frac{e_*}4+2\tau<\frac{e_*}2.
\]
By \eqref{eq:shortcircle}, its total boundary length squared is at most $16\pi\tau$. Since its defect is bounded by that of the enlarged cylinder, Proposition~\ref{prop:smallenergy} gives
\[
 \frac{e_*}4\le\E(u_j;P_j)\le4\Def(u_j;P_j)+16\pi c_1\tau.
\]
Passing to the limit contradicts $16\pi c_1\tau<e_*/8$. This proves the lemma.
\end{proof}

\begin{proposition}\label{prop:annulus}
Under \eqref{eq:R}, there are $\delta_0,C_0>0$ such that for every annulus $A=\{r<|z-z_0|<R\}$, $0<r<R$, with enlargement $2A=\{r/2<|z-z_0|<2R\}$, and every smooth map $u:2A\to Q$,
\begin{equation}\label{eq:annular}
 \Def(u;2A)<\delta_0\quad\Longrightarrow\quad\E(u;A)\le C_0.
\end{equation}
The same holds for $r=0$, interpreting $A,2A$ as discs of radii $R,2R$. The constants are independent of the radii and modulus.
\end{proposition}
\begin{proof}
For $r>0$, the change of variables $z=z_0+e^{t+i\theta}$ is conformal and identifies $A$ with the cylinder $(\log r,\log R)\times S^1$, and $2A$ with its enlargement by $\log2$ at each end. Apply Lemma~\ref{lem:cylinder}. For discs, conformal rescaling reduces the problem to $D_1\subset D_2$. If no bound existed, maps on $D_2$ with defect tending to zero could have energy on $D_1$ tending to infinity, contrary to the finite-cover consequence of Lemma~\ref{lem:localcompact}. Combine the constants for the two cases.
\end{proof}

\subsection{The sphere energy gap}
We use the annular decomposition theorem of Grigor'yan--Netrusov--Yau \cite[Corollary 3.12]{GNY}. In the form needed here, if $\nu$ is a finite non-atomic Radon measure on $\R^2$, then for every positive integer $m$ there are annuli $A_i$ (allowing discs) such that their enlargements $2A_i$ are pairwise disjoint and
\begin{equation}\label{eq:GNY}
 \nu(A_i)\ge c\nu(\R^2)/m,\qquad i=1,\ldots,m,
\end{equation}
where $c>0$ depends only on the Euclidean covering constant. The covering property required by that theorem holds in the Euclidean plane: every ball is covered by a uniformly bounded number of balls of half the radius. In our application the measure has a smooth density, so half-open or open annuli give the same integrals. The role of \eqref{eq:GNY} is to distribute a definite fraction of the total energy among many regions with disjoint enlargements; it is then enough to find just one enlargement of small defect.

\begin{proof}[Proof of Theorem~\ref{thm:A}, (i)$\Rightarrow$(ii)]
For a smooth sphere map $F:S^2\to Q$, take an orientation-preserving stereographic coordinate on $S^2\setminus\{p\}\simeq\C$. Its energy and defect measures on the plane have smooth densities, with total masses $\E(F)$ and $\Def(F)$, respectively. If $F$ is nonconstant, \eqref{eq:R} implies $\Def(F)>0$. Choose
\[
 m=\left\lfloor\frac{\Def(F)}{\delta_0}\right\rfloor+1
\]
with $\delta_0$ from Proposition~\ref{prop:annulus}. Apply \eqref{eq:GNY} to the energy measure, obtaining $m$ annuli. Nonnegativity of defect and disjointness imply $\sum_i\Def(F;2A_i)\le\Def(F)$, so at least one index satisfies $\Def(F;2A_i)\le\Def(F)/m<\delta_0$. For that index, \eqref{eq:annular} and \eqref{eq:GNY} give
\[
 c\E(F)/m\le\E(F;A_i)\le C_0.
\]
It follows that for all smooth sphere maps, including constants,
\begin{equation}\label{eq:affinegap}
 \E(F)\le\frac{C_0}c\left(1+\frac{\Def(F)}{\delta_0}\right).
\end{equation}

To remove the additive constant, separate small-energy maps from the rest. If $\E(F)\le e_*$, Proposition~\ref{prop:smallenergy} for the closed sphere gives $\E(F)\le4\Def(F)$. On the class of maps with $\E(F)\ge e_*/2$, if it is nonempty, we claim that the defect has a uniform positive lower bound $d_*>0$. Otherwise there would be $F_j$ with $\E(F_j)\ge e_*/2$ and $\Def(F_j)\to0$. By \eqref{eq:affinegap} the energies are uniformly bounded. Cover $S^2$ by the images of $D_{1/2}$ in finitely many conformal charts from $D_2$. Lemma~\ref{lem:localcompact} in each chart gives strong local $W^{1,2}$ convergence on $D_1$, after a common subsequence. The limits agree on overlaps by uniqueness of the $L^2$ limit. Since the images of $D_{1/2}$ cover the sphere, convergence is strong in $W^{1,2}(S^2)$ to a smooth zero-defect sphere $F$ with
\[
 \E(F)=\lim_j\E(F_j)\ge e_*/2>0.
\]
Restricting it to an affine chart contradicts \eqref{eq:R}. The lower bound $d_*$ is proved. For maps with $\E(F)\ge e_*/2$, \eqref{eq:affinegap} now yields
\[
 \E(F)\le \frac{C_0}c(d_*^{-1}+\delta_0^{-1})\Def(F).
\]
Together with the small-energy estimate this gives a uniform constant $C_*$ for every smooth sphere map. If the large-energy class is empty, the small-energy estimate suffices. This completes the implication (i)$\Rightarrow$(ii).
\end{proof}

The reductions in Section~\ref{sec:geometry} now establish all assertions of Theorem~\ref{thm:A}, Theorem~\ref{thm:B} and Corollary~\ref{cor:almost}. Notice that the argument for sphere coercivity uses neither simple connectivity of $Q$ nor a closedness hypothesis on $\beta$. The compactness result, the small-energy inequality, and the energy selection on cylinders concern arbitrary smooth maps; no stationarity hypothesis is involved.

\section{Extension across polar and pluripolar sets}\label{sec:extension}

The proof of Theorem~\ref{thm:C} has two ingredients. The first is finite-energy removability for zero-defect maps, which we derive from the regularity theorem above. The second is the use of Theorem~\ref{thm:B} on sublevel sets of a potential whose flux is independent of the level. This independence removes any dependence on the geometry or number of components of the inner boundary.

\subsection{Evans potentials and removability}
We use the convention $-\Delta_zG_\Omega(z,\zeta)=2\pi\delta_\zeta$ for the positive Green function. For disconnected domains it is understood componentwise, and is zero between distinct components.

\begin{lemma}\label{lem:evans}
Let $\Omega\subset\C$ be a bounded open set with smooth boundary and finitely many connected components, and $\varnothing\ne E\Subset\Omega$ a compact polar set meeting every component. There exists a finite positive measure $\mu$ supported on $E$ such that the Green potential
\[
 p(z)=\int_EG_\Omega(z,\zeta)\dd\mu(\zeta)
\]
is positive, finite and harmonic on $\Omega\setminus E$, is zero continuously at $\partial\Omega$, and tends uniformly to $+\infty$ as $z$ approaches $E$. Moreover $-p$ is subharmonic on $\Omega$ with $\{-p=-\infty\}=E$, and for every regular value $t>0$,
\begin{equation}\label{eq:flux}
 \int_{\{p=t\}}|\nabla p|\ds=2\pi\mu(E)=:c_p>0.
\end{equation}
\end{lemma}
\begin{proof}
On each component $\Omega_\nu$, the Evans theorem for the compact polar set $E_\nu=E\cap\Omega_\nu$ gives a probability measure $\mu_\nu$ supported on $E_\nu$ whose logarithmic potential $q_\nu(z)=\int_{E_\nu}\log(1/|z-\zeta|)\dd\mu_\nu(\zeta)$ is $+\infty$ on $E_\nu$ and finite and harmonic off it (see \cite[Proposition 2.9]{Levenberg}). The potential is smooth near $\partial\Omega_\nu$. Subtract its harmonic extension of the boundary values, which is bounded, to obtain the Green potential $p_\nu$. It is positive off $E_\nu$ by positivity of the Green function. Its lower semicontinuous extension is $+\infty$ on $E_\nu$. The open superlevel sets $\{p_\nu>M\}$ contain $E_\nu$ for each finite $M$, which proves uniform divergence by compactness. Sum the finitely many measures and potentials over the components. Distributionally,
\[
 -\Delta p=2\pi\mu.
\]
Thus $-p$ is subharmonic, with the asserted minus-infinity set.

For a regular $t>0$, choose $\phi\in C_c^\infty(\Omega)$ equal to one near $\{p\ge t\}\cup E$, which is compactly contained in $\Omega$. Pairing the equation with $\phi$ gives
\[
 2\pi\mu(E)=\int_{\Omega\setminus E}\nabla p\cdot\nabla\phi\dA.
\]
The integrand is supported away from $E$ and vanishes on $\{p\ge t\}$. On the sublevel domain $\{p<t\}$, the potential is smooth and harmonic, so Green's formula gives the boundary integral $\int \phi\partial_n p\ds$. On $\partial\Omega$, $\phi=0$; on $\{p=t\}$, $\phi=1$ and the outward normal is $\nabla p/|\nabla p|$. This proves \eqref{eq:flux}.
\end{proof}

In dimension two a polar set has zero logarithmic capacity and zero Lebesgue measure. The following argument exhibits directly the cutoff functions of vanishing Dirichlet energy that allow a Sobolev extension across the polar set. The regularity of weak zero-defect maps then upgrades that extension to a smooth map.

\begin{lemma}\label{lem:zeroextend}
Let $(Q,h)$ be a compact Riemannian manifold with a smooth semicalibration $\beta$. Let $P\Subset\D$ be compact and polar. A smooth zero-defect map $u:\D\setminus P\to Q$ of finite energy in a neighborhood of $P$ extends uniquely to a smooth zero-defect map on $\D$.
\end{lemma}
\begin{proof}
Assume $P\ne\varnothing$. Choose a smooth relatively compact neighborhood $G$ of $P$, lying in the region of finite energy, with finitely many components all meeting $P$. Such a neighborhood is obtained as a regular superlevel set of a smooth cutoff supported in the given region, discarding components disjoint from $P$. Take the Evans potential $p$ on $G$ given by Lemma~\ref{lem:evans}. For $t>0$ define
\[
 \chi_t=\max(0,1-p/t)\quad\text{on }G\setminus P.
\]
It vanishes near $P$ and tends pointwise to one on $G\setminus P$, with $0\le\chi_t\le1$. By the chain rule for Lipschitz functions, its weak derivative is $-dp/t$ where $p<t$, and zero where $p>t$. Coarea and \eqref{eq:flux} give
\begin{equation}\label{eq:cutoffenergy}
 \int_{G\setminus P}|d\chi_t|^2\dA
 =\frac1{t^2}\int_{\{p<t\}}|\nabla p|^2\dA
 =\frac1{t^2}\int_0^t\left(\int_{\{p=s\}}|\nabla p|\ds\right)\dd s
 =\frac{c_p}{t}.
\end{equation}
Sard's theorem allows the flux formula to be used for almost every $s$. In particular $\|d\chi_t\|_2\to0$.

In a fixed isometric Euclidean embedding, the map $u$ is bounded and $du\in L^2(G\setminus P)$. Extend its components arbitrarily on the measure-zero set $P$. For a test function $\phi\in C_c^\infty(G)$, the function $\chi_t\phi$ lies in $W^{1,2}$ with compact support away from $P$ and may be approximated there by smooth compactly supported functions. Integration by parts for each component $u^a$ gives
\begin{align*}
 \int_{G\setminus P}u^a\chi_t\partial_i\phi\dA
 ={}&-\int_{G\setminus P}(\partial_i u^a)\chi_t\phi\dA
      -\int_{G\setminus P}u^a\phi\partial_i\chi_t\dA.
\end{align*}
The final term is bounded in absolute value by $\|u^a\phi\|_2\|d\chi_t\|_2$, which tends to zero by \eqref{eq:cutoffenergy}. Dominated convergence applies to the other two terms, since $u$ is bounded and its derivatives are in $L^2$. Hence
\[
 \int_G u^a\partial_i\phi\dA=-\int_G(\partial_i u^a)\phi\dA,
\]
where the original derivatives are extended arbitrarily on $P$. This proves that the extension is in $W^{1,2}(G)$ and has no additional distributional derivative on $P$. It is $Q$-valued almost everywhere and still has zero defect almost everywhere. Lemma~\ref{lem:weakregularity} supplies a smooth zero-defect representative on $G$. By continuity and equality almost everywhere, it agrees with the original map on $G\setminus P$, so it glues to the original map on $\D\setminus P$. Density of $\D\setminus P$ proves uniqueness.
\end{proof}

\begin{proposition}\label{prop:finitearea}
Under the assumptions of Theorem~\ref{thm:C}, the map $f$ extends holomorphically to $\D$ if and only if it has finite area in some relatively compact neighborhood of $E$.
\end{proposition}
\begin{proof}
If the extension $\widetilde f$ exists, choose $E\subset U\Subset\D$. The compact set $\overline U$ has a finite covering by relatively compact source neighborhoods whose images lie in local analytic models of $X$. On smaller neighborhoods the holomorphic coordinate maps of $\widetilde f$ have bounded derivatives, and the metric is induced by a smooth ambient Hermitian metric. Thus $\widetilde f^*\omega_h$ has locally bounded density and $\int_{U\setminus E}f^*\omega_h<\infty$.

Conversely take the ambient model of Lemma~\ref{lem:ambientComplex}. Then $u=\iota\circ f$ is zero-defect for $\beta_0$ and
\[
 \E(u;U\setminus E)=A(u;U\setminus E)=\int_{U\setminus E}f^*\omega_h<\infty.
\]
Lemma~\ref{lem:zeroextend} gives a smooth zero-defect extension $\widetilde u$ on $\D$. Its image remains in the closed set $\iota(X)$ by continuity and density of the complement of $E$. The converse assertion of Lemma~\ref{lem:ambientComplex} now gives the holomorphic extension $\iota^{-1}\circ\widetilde u$. Uniqueness follows from the same density argument.
\end{proof}

\subsection{Cluster sets and pluripolar extension}
\begin{proposition}\label{prop:clusterarea}
Under the assumptions of Theorem~\ref{thm:C}, suppose $K_E(f)$ is Brody hyperbolic. Then there are a relatively compact neighborhood $U_0$ of $E$ in $\D$ and a constant $C>0$ such that for every smooth open set $\Omega$ with $E\Subset\Omega\Subset U_0$ and finitely many connected components,
\begin{equation}\label{eq:clusterarea}
 \int_{\Omega\setminus E}f^*\omega_h\le C\length_h(f|_{\partial\Omega}).
\end{equation}
In particular the area is finite near $E$. The constant is independent of the number of boundary components of $\Omega$.
\end{proposition}
\begin{proof}
Suppose first that $E\ne\varnothing$. By Theorem~\ref{thm:B}, $K_E(f)$ has a neighborhood $V$ in $X$ in which the uniform area--boundary inequality holds with constant $C$. We claim $f(U_0\setminus E)\subset V$ for some relatively compact neighborhood $U_0$ of $E$. Otherwise there would be $z_j\to E$ with $f(z_j)\notin V$. A subsequence of their images would converge, by compactness of $X$, to a point of $X\setminus V$. The definition of the cluster set would place this point in $K_E(f)\subset V$, a contradiction.

Fix $E\Subset\Omega\Subset U_0$. Components of $\Omega$ not meeting $E$ can be treated directly by Theorem~\ref{thm:B}, since their closures are disjoint from $E$ and lie in $U_0$. We may thus restrict to the union of components meeting $E$. Take the Evans potential $p$ from Lemma~\ref{lem:evans}. Set, for $t>0$,
\[
 \begin{gathered}
 \Sigma_t=\{z\in\Omega\setminus E:p(z)<t\},\qquad
 A(t)=\int_{\Sigma_t} f^*\omega_h,\\
 L(t)=\length_h(f|_{\{p=t\}}),\qquad L_0=\length_h(f|_{\partial\Omega}).
 \end{gathered}
\]
The length $L(t)$ is used at regular values and can be defined arbitrarily at critical values. Each $\Sigma_t$ has compact closure disjoint from $E$. For a regular value, the level is a compact smooth one-dimensional submanifold and has finitely many circle components. Thus the closure of $\Sigma_t$ is a finite union of compact genus-zero surfaces, with total boundary consisting of the fixed boundary and the level curves. All their images lie in $V$. Summing the uniform inequality of Theorem~\ref{thm:B} gives
\begin{equation}\label{eq:AtLt}
 A(t)\le C(L_0+L(t)).
\end{equation}
The independence of $C$ from the number of boundary components is essential here.

Write $f^*h=\lambda^2|dz|^2$, where $\lambda\ge0$ is continuous and $\lambda^2$ is smooth. In particular, $A(t)=\int_{\Sigma_t}\lambda^2\dA$ and $L(t)=\int_{\{p=t\}}\lambda\ds$. The potential is nonconstant on each component of $\Omega\setminus E$: the relative boundary of any such component in its ambient connected component meets $E$, and $p$ diverges there. Since $p$ is harmonic, its critical set is discrete on each such component (the holomorphic derivative is not identically zero), and hence has planar measure zero. Sard's theorem also gives a null set of critical values. For $0<s<t<\infty$, coarea on the compactly contained potential layer gives
\[
 A(t)-A(s)=\int_s^t\left(\int_{\{p=\tau\}}\frac{\lambda^2}{|\nabla p|}\ds\right)\dd\tau.
\]
The critical set and individual level sets have zero planar measure. It follows that $A$ is locally absolutely continuous on $(0,\infty)$ and
\[
 A'(t)=\int_{\{p=t\}}\frac{\lambda^2}{|\nabla p|}\ds\quad\text{a.e.}
\]
On regular levels Cauchy--Schwarz, with the flux \eqref{eq:flux}, gives
\begin{equation}\label{eq:Ltflux}
 L(t)^2\le\left(\int_{\{p=t\}}|\nabla p|\ds\right)
             \left(\int_{\{p=t\}}\frac{\lambda^2}{|\nabla p|}\ds\right)
 =c_p A'(t).
\end{equation}
This is the reason for using the Evans potential rather than a distance cutoff: the first factor does not grow when the level splits into many components.

Combining \eqref{eq:AtLt} and \eqref{eq:Ltflux}, $A(t)\le C L_0+C\sqrt{c_p A'(t)}$ almost everywhere. We claim $A(t)\le CL_0$ for every $t>0$. Otherwise for some $T>0$ the nondecreasing function $b(t)=A(t)-CL_0$ is positive on $[T,\infty)$. The inequality gives $b'(t)\ge b(t)^2/(C^2c_p)$ almost everywhere. The function $1/b$ is locally absolutely continuous there, so
\[
 \frac1{b(t)}-\frac1{b(T)}=-\int_T^t\frac{b'(s)}{b(s)^2}\dd s
 \le-\frac{t-T}{C^2c_p}.
\]
For large finite $t$ the right-hand side makes $1/b(t)$ negative, which is impossible. This proves the claimed uniform area bound. The sublevel domains increase to $\Omega\setminus E$ as $t\to\infty$, so monotone convergence gives \eqref{eq:clusterarea}. The omitted components can be added with the same constant, and the constant $c_p$ disappears from the final estimate. If $E=\varnothing$, take $U_0=\varnothing$; finite area near the empty set is immediate.
\end{proof}

\begin{proof}[Proof of Theorem~\ref{thm:C}]
Proposition~\ref{prop:finitearea} gives (i)$\Leftrightarrow$(ii), and Proposition~\ref{prop:clusterarea} gives (iii)$\Rightarrow$(ii). Suppose $f$ has a holomorphic extension $\widetilde f$. Then
\[
 K_E(f)=\widetilde f(E).
\]
Indeed, every point of $E$ is approached from its complement, giving one inclusion by continuity; conversely a cluster point is the limit of $f(z_j)$ with $\dist(z_j,E)\to0$, and a subsequence of $z_j$ converges to a point of $E$ by compactness. The equality also holds for $E=\varnothing$.

In any relatively compact local analytic model $j:V\hookrightarrow\C^m$ of $X$, the set $j(\widetilde f(E)\cap V')$ has zero two-dimensional Hausdorff measure whenever $V'\Subset V$. To see this, cover the compact subset $E\cap\widetilde f^{-1}(\overline{V'})$ by finitely many relatively compact discs whose images lie in $V$. On each smaller disc the coordinate map $j\circ\widetilde f$ is Lipschitz, and $E$ has zero $\Htwo$-measure. Its image has zero $\Htwo$-measure as well.

If there were a nonconstant entire curve $g$ with image in $\widetilde f(E)$, then in some such model a component of $j\circ g$ would have nonzero derivative at a source point. By the holomorphic inverse function theorem its image on a small disc would project onto a nonempty open subset of $\C$. Since the coordinate projection is 1-Lipschitz, the image of that disc in the analytic model would have positive $\Htwo$-measure. This contradicts the preceding zero-measure assertion. Thus the cluster set is Brody hyperbolic, proving (i)$\Rightarrow$(iii).
\end{proof}

\begin{lemma}\label{lem:radialpolar}
Let $P$ be a relatively closed polar set in $D_R$. For every $0<a<b<R$ there exists $r\in(a,b)$ with $\partial D_r\cap P=\varnothing$.
\end{lemma}
\begin{proof}
Otherwise for $a<a'<b'<b$ the compact polar set $K=P\cap\{a'\le|z|\le b'\}$ would have radial image $[a',b']$. The map $z\mapsto|z|$ is 1-Lipschitz. For a compact planar set and a 1-Lipschitz map, logarithmic capacity cannot increase: compare pairwise distances in the definition of the $m$-point transfinite diameter, then pass to the limit (see \cite{Saff}). Thus $\caplog([a',b'])\le\caplog(K)=0$, contradicting $\caplog([a',b'])=(b'-a')/4>0$.
\end{proof}

\begin{corollary}\label{cor:disc}
Let $X$ be a compact Kobayashi-hyperbolic complex space and $P\subset\D$ a relatively closed polar set. Every holomorphic map $\D\setminus P\to X$ extends uniquely to $\D$, and restriction is a homeomorphism for the compact-open topology.
\end{corollary}
\begin{proof}
Choose a Hermitian metric on $X$ using local analytic models and a smooth partition of unity. For each $p\in P$, choose a relatively compact disc centered at $p$ with boundary disjoint from $P$, by Lemma~\ref{lem:radialpolar}. The singular set inside that disc is compact and polar. Since every entire curve in $X$ is constant, every local cluster set is Brody hyperbolic. After rescaling, Theorem~\ref{thm:C} gives extension in the disc. The local extensions agree on overlaps by continuity and density of the complement of $P$, so they glue to the required extension.

Suppose $f_j\to f$ locally uniformly on $\D\setminus P$, and let $\widetilde f_j,\widetilde f$ be their extensions. Fix a disc $D_p$ as above and a point of its boundary outside $P$. Convergence at that point shows that the images of the extensions on $D_p$ eventually lie in the same connected component of $X$ as $\widetilde f(D_p)$: the connected components of a compact complex space are finitely many and open and closed, and the maps are continuous on the closed disc. On that component, the Kobayashi distance induces the original topology. In fact the Kobayashi distance is upper semicontinuous in the original topology; the identity from the compact component with its original topology to the Hausdorff Kobayashi metric space is continuous and bijective, hence is a homeomorphism. Distance decrease for maps from $D_p$ gives equicontinuity on its compact subdiscs. Compactness of the target and Arzel\`a--Ascoli therefore give a locally uniformly convergent subsubsequence of every subsequence. A locally uniform limit of holomorphic maps into a complex space is holomorphic (as can be checked in local analytic embeddings), and the limit must agree with $f$ away from $P$. By uniqueness it equals $\widetilde f$. Thus the full sequence converges locally uniformly on $D_p$. Finite coverings of compact subsets and the known convergence away from $P$ prove locally uniform convergence on $\D$. This is continuity of the extension operator, since the compact-open topology of these mapping spaces is metrizable by a countable compact exhaustion. The restriction operator is continuous and bijective, hence is a homeomorphism.
\end{proof}

\begin{proof}[Proof of Corollary~\ref{cor:pluri}]
Recall that $E\subset M$ is locally pluripolar if near each point it is contained in the minus-infinity set of a plurisubharmonic function not identically minus infinity on a connected neighborhood. The theorem of Thai--Mai \cite[Theorem 4]{ThaiMai} asserts that a pseudoconvex complex space with the weak one-dimensional polar extension property has the pluripolar extension and convergence property. Here pseudoconvexity means that the plurisubharmonically convex hull of every compact subset is compact; the weak one-dimensional property concerns holomorphic maps from the complement of relatively closed polar sets in the disc. Corollary~\ref{cor:disc} gives that property, including convergence.

To verify the convexity hypothesis, every global plurisubharmonic function on a compact complex space is constant on each connected component, by the maximum principle on compact irreducible components and agreement at their intersections. Conversely, a function constant separately on each connected component is plurisubharmonic. A compact complex space has finitely many connected components. Hence the plurisubharmonic hull of a compact set is precisely the union of the connected components it meets, and is compact. The cited dimension-reduction theorem gives both extension across $E$ and preservation of locally uniform convergence. Density of $M\setminus E$ gives uniqueness. Restriction is therefore bijective and continuous with continuous inverse in the compact-open topology, as asserted.
\end{proof}

\section{Entire curves in symplectic manifolds}\label{sec:symplectic}

We prove Theorem~\ref{thm:D} through a more general criterion. The idea is to place a large portion of the universal cover in a projective space, produce a pseudoholomorphic sphere of controlled area there, and cut it along levels of a suitable exhaustion function. The genus-zero inequality applies to these cut surfaces, even when the number of boundary components is large. If no entire curve exists, it forces exponential area growth, which is incompatible with a subexponential bound on the size of the ambient projective line.

For a symplectic form $\omega$ and an $\omega$-tame almost complex structure $J$, put
\begin{equation}\label{eq:tamedmetric}
 g_J(v,w)=\tfrac12\big(\omega(v,Jw)+\omega(w,Jv)\big).
\end{equation}
Tameness gives $g_J(v,v)=\omega(v,Jv)>0$ for $v\ne0$. The identity $g_J(Jv,Jw)=g_J(v,w)$ follows from $J^2=-\Id$ and skew-symmetry of $\omega$. Thus $g_J$ is a $J$-Hermitian metric. If $u$ is $J$-holomorphic, then $u_y=Ju_x$ in conformal coordinates, so
\[
 u^*\omega(\partial_x,\partial_y)=\omega(u_x,Ju_x)=g_J(u_x,u_x),
 \qquad u^*g_J=g_J(u_x,u_x)|dz|^2.
\]
Consequently
\begin{equation}\label{eq:symplecticarea}
 A_{g_J}(u)=\int u^*\omega.
\end{equation}
This uses tameness, not compatibility of $J$ with $\omega$.

\subsection{Subexponential growth and symplectic embeddings}
The following statement allows the area function to have a singular part in its distributional derivative. Such a part is nonnegative and does not interfere with the area-growth argument.

\begin{proposition}\label{prop:growth}
Let $(Y,J,g)$ be a compact almost Hermitian manifold. Fix $s_0\in\R$. Suppose that for each sufficiently large $R$ and almost every $s\in(s_0,R)$ there is a $J$-holomorphic map $w_{R,s}:\Sigma_{R,s}\to Y$, smooth up to the boundary, where $\Sigma_{R,s}$ is compact and every connected component has genus zero. Let $a_R(s)$ and $\ell_R(s)$ denote its area and total boundary length. Assume that $a_R$ has a finite nondecreasing representative on $[s_0,R]$, that $\ell_R$ is measurable, and that for constants $c,C_0>0$ independent of $R$,
\begin{equation}\label{eq:growthhyp}
 a_R(s_0)\ge c,\qquad
 \ell_R(s)\le C_0 a'_{R,\mathrm{ac}}(s)\ \text{a.e.},\qquad
 \log a_R(R)=o(R),
\end{equation}
where $a'_{R,\mathrm{ac}}$ is the density of the absolutely continuous part of the distributional derivative of $a_R$. Then there exists a nonconstant $J$-holomorphic map $\C\to Y$.
\end{proposition}
\begin{proof}
If every entire $J$-holomorphic map is constant, Corollary~\ref{cor:almost} gives a constant $C$ with $a_R(s)\le C\ell_R(s)$ at admissible levels. Thus $a'_{R,\mathrm{ac}}(s)\ge\kappa a_R(s)$ almost everywhere, where $\kappa=(CC_0)^{-1}>0$. As $a_R\ge c$ and is nondecreasing, the function $\log a_R$ is a finite nondecreasing function of bounded variation on the interval. Its absolutely continuous derivative is $a'_{R,\mathrm{ac}}/a_R$, by the ordinary chain rule at points of differentiability. Its singular derivative is nonnegative by monotonicity. In terms of measures,
\[
 D(\log a_R)=\frac{a'_{R,\mathrm{ac}}}{a_R}\dd s+D^s(\log a_R)\ge\kappa\dd s.
\]
Integrating on the interval, using one-sided endpoint limits and monotonicity to compare with the chosen endpoint values, we get
\[
 \log a_R(R)-\log a_R(s_0)\ge\kappa(R-s_0).
\]
This contradicts the subexponential growth in \eqref{eq:growthhyp}.

The same measure argument, without assuming the absence of entire curves, gives the useful quantitative statement
\begin{equation}\label{eq:ratioint}
 \int_{s_0}^R\frac{\ell_R(s)}{a_R(s)}\dd s
 \le C_0\int_{s_0}^R\frac{a'_{R,\mathrm{ac}}(s)}{a_R(s)}\dd s
 \le C_0\log\frac{a_R(R)}{a_R(s_0)}=o(R).
\end{equation}
In particular there are admissible levels at which $\ell_R(s)/a_R(s)\to0$: choose a level with ratio at most twice the mean of the ratio (or any admissible level of zero ratio when that mean is zero).
\end{proof}

\begin{proposition}\label{prop:embeddingcriterion}
Let $(X,\omega)$ be a compact connected symplectic manifold of dimension $2n$, $n\ge1$, and $J$ a smooth $\omega$-tame almost complex structure. Write $\pi:(\widetilde X,\widetilde\omega)\to(X,\omega)$ for its connected universal cover and $\widetilde g_J$ for the lift of \eqref{eq:tamedmetric}. Suppose there is a smooth proper function $\rho:\widetilde X\to[1,\infty)$ such that $|d\rho|_{\widetilde g_J}\le C_\rho$ and $\rho(x_0)=1$ at a point $x_0$. Suppose further that for each sufficiently large $R$ there is a symplectic embedding
\begin{equation}\label{eq:embeddinghyp}
 \Psi_R:(\{\rho<4R\},\widetilde\omega)\hookrightarrow (B(b_R),\omega_{\rm st}),
 \qquad \log b_R=o(R),
\end{equation}
where $B(b_R)$ is the standard symplectic ball in $\C^n$. Then $X$ admits a nonconstant $J$-holomorphic map $\C\to X$.
\end{proposition}
\begin{proof}
Write $g=g_J$, and let $\widetilde J,\widetilde g$ denote the lifts. We will construct the surfaces required by Proposition~\ref{prop:growth}.

\emph{A projective compactification of each exhaustion region.} Normalize the Fubini--Study form $\Omega_R$ on $\CP^n$ by $\int_{\CP^1}\Omega_R=\pi b_R^2$. The standard affine chart with this form is symplectomorphic to the open standard ball $B(b_R)$ by the radial map $w\mapsto b_R w/\sqrt{1+|w|^2}$. This identity follows by differentiating the radial K\"ahler potential $\log(1+|w|^2)$, with the normalization just chosen. Composing the inverse of this map with $\Psi_R$ gives a symplectic embedding
\[
 \iota_R:\{\rho<4R\}\hookrightarrow(\CP^n,\Omega_R),\qquad \iota_R^*\Omega_R=\widetilde\omega,
\]
with image disjoint from the hyperplane at infinity $H_\infty$. On $U_R=\iota_R(\{\rho<4R\})$ transport $\widetilde J$ by this embedding, obtaining an $\Omega_R$-tame structure $J'$.

We extend $J'$ to a tame structure on $\CP^n$, retaining it on the image of $\{\rho\le3R\}$. Here is the linear algebra behind the extension. Let $J_0$ be the standard compatible structure and let $g_0=\Omega_R(\cdot,J_0\cdot)$. The operator $J'+J_0$ is invertible: a nonzero vector in its kernel would satisfy $\Omega_R(v,J'v)=-\Omega_R(v,J_0v)<0$. Set
\[
 B=(J'+J_0)^{-1}(J_0-J').
\]
Because $(J'+J_0)J_0=J'(J'+J_0)$ and $(J_0-J')J_0=-J'(J_0-J')$, direct multiplication gives $BJ_0=-J_0B$. Also $\Id+B=(J'+J_0)^{-1}(2J_0)$ is invertible. The defining relation for $B$ is equivalent to $J'(\Id+B)=J_0(\Id-B)=(\Id+B)J_0$, and hence $J'=(\Id+B)J_0(\Id+B)^{-1}$. For every $v$,
\begin{align*}
 \Omega_R((\Id+B)v,J'(\Id+B)v)
 &=\Omega_R(v+Bv,J_0v-J_0Bv)\\
 &=|v|_0^2-|Bv|_0^2.
\end{align*}
The mixed terms cancel by the symmetry of $g_0$. Tameness therefore gives $\|B\|_0<1$ pointwise. By properness of $\rho$ choose a smooth cutoff $\chi_R$ compactly supported in $U_R$, equal to one on $\iota_R(\{\rho\le3R\})$, with $0\le\chi_R\le1$. Extend $B_R=\chi_R B$ by zero outside $U_R$ and put
\[
 J_R=(\Id+B_R)J_0(\Id+B_R)^{-1}.
\]
The operator $B_R$ still anticommutes with $J_0$ and has norm less than one. The preceding calculation gives tameness of $J_R$ and $J_R=J'$ on $\iota_R(\{\rho\le3R\})$.

By Gromov's projective-line theorem \cite[Theorem 0.2.B]{Gromov}, for the tame structure $J_R$ there exists a $J_R$-holomorphic sphere $u_R:S^2\to\CP^n$ in the projective-line class, passing through $\iota_R(x_0)$ and a point $p_\infty\in H_\infty$. Denote corresponding parameter points by $z_R,z_\infty$. The theorem is used only in this form: a sphere of the fixed line homology class can be required to meet the two given points. Homological invariance of symplectic area then gives
\begin{equation}\label{eq:linearea}
 \int_{S^2}u_R^*\Omega_R=\pi b_R^2.
\end{equation}

\emph{Area functions of the cut surfaces.} Choose a smooth nondecreasing function $\vartheta_R:[1,\infty)\to[1,\infty)$ equal to the identity on $[1,2R]$, strictly greater than $2R$ on $(2R,\infty)$, and constant for $s\ge3R$. Set $H_R=\vartheta_R\circ\rho\circ\iota_R^{-1}$ on $U_R$ and extend by the same constant to the complement. Properness of $\rho$ and constancy near the exterior of the smaller exhaustion give a globally smooth function. Its sublevel set below $2R$ is precisely the image of $\{\rho<2R\}$. Define $h_R=H_R\circ u_R$ on $S^2$. On $\{h_R<2R\}$ put
\[
 v_R=\iota_R^{-1}\circ u_R,\qquad w_R=\pi\circ v_R.
\]
These maps are respectively $\widetilde J$- and $J$-holomorphic, because $J_R=J'$ on the relevant region. Moreover
\begin{equation}\label{eq:pullbacksympl}
 u_R^*\Omega_R=v_R^*\widetilde\omega=w_R^*\omega.
\end{equation}
For $s\le R$ define
\[
 a_R(s)=\int_{\{h_R<s\}}u_R^*\Omega_R,
 \qquad \ell_R(s)=\length_g(w_R|_{\{h_R=s\}})
\]
at regular values for the length, and set the length to zero at other values. The area is finite and nondecreasing, since $J_R$ is tame. Equation \eqref{eq:linearea} yields $a_R(R)\le\pi b_R^2$.

\emph{A uniform lower bound on an interior level.} Let $q=\pi(x_0)$. Fix $r>0$ small enough that the ball $B_g(q,3r)$ is evenly covered and lies in a normal coordinate neighborhood, and that $2r$ is below a monotonicity radius for pseudoholomorphic curves on the fixed compact target. Let $V$ be the lifted component of $B_g(q,2r)$ containing $x_0$. The restriction of $\pi$ to $V$ is a diffeomorphism onto this ball preserving the Riemannian metric tensor. Its closure is compact, since the lifting extends over the closed ball of radius $2r$ inside the evenly covered ball of radius $3r$. Choose a fixed $s_0>1$ with $\overline V\subset\{\rho<s_0\}$. For large $R$, this closure lies in $\{\rho<3R\}$.

On $O_R=u_R^{-1}(\iota_R(V))$ the map $w_R$ is defined by the same formula, and the function $d_g(q,w_R)^2$ is smooth by the choice of the normal neighborhood. By Sard's theorem choose $t_R\in(r,2r)$ with $t_R^2$ a regular value of this function. The closed ball of radius $t_R$ in $X$ lifts to a compact ball $\overline V_{t_R}\Subset V$. Thus $u_R^{-1}(\iota_R(\overline V_{t_R}))$ is a compact smooth subsurface of the parameter sphere, with boundary at the regular level. Let $S_R$ be its component containing $z_R$. It has nonempty boundary: otherwise it is open and closed in $S^2$, hence is the whole sphere, which would contradict $u_R(z_\infty)=p_\infty$. On $S_R$ the map $w_R$ is $J$-holomorphic, passes through $q$ in the interior, and has boundary on the sphere of radius $t_R$ about $q$. In particular it is nonconstant.

Apply local area monotonicity for pseudoholomorphic curves on the fixed almost Hermitian target (see \cite{Fish,BEHWZ}). In the form used here, a nonconstant curve passing through the center of a ball of radius $r$ and having its boundary outside that ball has area at least a fixed multiple of $r^2$, for radii below a uniform local threshold. The estimate follows from the local monotonicity inequality for the area of a curve in metric balls; at a branch point one can also apply it at nearby regular points in smaller balls. All constants are independent of $R$, since the target data used here are $(X,\omega,J,g)$, not the varying projective metric. Hence by \eqref{eq:symplecticarea} and \eqref{eq:pullbacksympl},
\[
 a_R(s_0)\ge\int_{S_R}u_R^*\Omega_R=\int_{S_R}w_R^*\omega\ge c_*r^2=:c>0.
\]

\emph{Length and the absolutely continuous derivative of area.} On $\{h_R<R\}$, $h_R=\rho\circ v_R$, and the pullback metric has the form $v_R^*\widetilde g=w_R^*g=\lambda_R^2 g_{S^2}$, with $\lambda_R\ge0$ continuous. Thus the bound on the gradient of $\rho$ implies
\[
 |\nabla h_R|_{g_{S^2}}\le C_\rho\lambda_R.
\]
For $s_0<s<t<R$, the coarea formula gives
\begin{align*}
 \int_s^t\ell_R(\tau)\dd\tau
 &=\int_{\{s<h_R<t\}}\lambda_R|\nabla h_R|\dd V_{S^2}\\
 &\le C_\rho\int_{\{s<h_R<t\}}\lambda_R^2\dd V_{S^2}.
\end{align*}
To make the conclusion precise even if a critical level carries positive area, let $\nu_R=(h_R)_*(u_R^*\Omega_R)$ be the positive pushforward measure on the real line. The definition of $a_R$ gives $Da_R=\nu_R$ on $(s_0,R)$. The preceding inequality and \eqref{eq:pullbacksympl} imply $\ell_R(s)\dd s\le C_\rho\nu_R$ as measures (first on open intervals, then on all Borel sets by regularity). Comparing absolutely continuous parts gives
\begin{equation}\label{eq:acbound}
 \ell_R(s)\le C_\rho a'_{R,\mathrm{ac}}(s)\qquad\text{a.e.}
\end{equation}
The length function is measurable by coarea, or by smooth dependence of regular levels locally in the regular-value set.

For regular $s\in(s_0,R)$ the surface $\Sigma_{R,s}=\{h_R\le s\}$ is compact, smooth and has genus-zero components, being a subsurface of $S^2$. It excludes $z_\infty$. The restriction $w_{R,s}$ is $J$-holomorphic up to its boundary, has area $a_R(s)$ by \eqref{eq:pullbacksympl}, and has boundary length $\ell_R(s)$. Regular values form a set of full measure by Sard's theorem. Finally,
\[
 c\le a_R(s_0)\le a_R(R)\le\pi b_R^2,
 \qquad \log b_R=o(R),
\]
so $\log a_R(R)=o(R)$. All hypotheses of Proposition~\ref{prop:growth} are verified. This proves the assertion.
\end{proof}

\subsection{Polynomial symplectic coordinates on nilpotent groups}
We now verify the growth hypotheses on the universal cover of a compact symplectic nilmanifold with invariant form. It is not necessary for the global symplectic coordinates to preserve or be uniformly comparable to the lifted metric. Only a polynomial growth bound relative to a proper function of bounded gradient is needed.

\begin{lemma}\label{lem:nilcoords}
Let $G$ be a connected simply connected nilpotent Lie group of dimension $2n$ with a left-invariant symplectic form $\widetilde\omega$. There is a symplectomorphism $\Phi:(G,\widetilde\omega)\to(\R^{2n},\omega_{\rm st})$ for which $\Phi$ and $\Phi^{-1}$ are polynomial in exponential coordinates. If $\Gamma\subset G$ is a cocompact discrete subgroup and $\widetilde g$ is the lift of a Riemannian metric on $\Gamma\backslash G$, there are a smooth proper function $\rho:G\to[1,\infty)$ and constants $C_0,C_1,m>0$ with
\begin{equation}\label{eq:nilgrowth}
 \rho(e)=1,\qquad |d\rho|_{\widetilde g}\le C_0,\qquad |\Phi(x)|\le C_1\rho(x)^m.
\end{equation}
\end{lemma}
\begin{proof}
We use induction on $n$, reducing the dimension by two using a central element. Recall that the exponential map of a connected simply connected nilpotent Lie group is a global diffeomorphism, and group multiplication in exponential coordinates is polynomial by the finite Baker--Campbell--Hausdorff (BCH) formula. For $n=1$ the group is abelian; a nondegenerate invariant form on $\R^2$ is $c\dd x\wedge\dd y$ for $c\ne0$, and the coordinate change $(x,y)\mapsto(x,cy)$ suffices.

Let $\mathfrak g$ be the Lie algebra and $Z\ne0$ a central element. The one-form $\alpha=\iota_Z\widetilde\omega$ is nonzero by nondegeneracy. For left-invariant vectors $U,V$, closedness and centrality give
\[
 0=d\widetilde\omega(Z,U,V)=-\widetilde\omega([U,V],Z),
\]
so $\alpha([U,V])=0$. Consequently $\mathfrak h=\ker\alpha$ is a codimension-one ideal containing $Z$. The subgroup $H=\exp\mathfrak h$ is closed, normal and simply connected. The kernel of $\widetilde\omega|_{\mathfrak h}$ is exactly $\R Z$: indeed $\mathfrak h$ is the symplectic orthogonal of $Z$ and $\mathfrak h^{\widetilde\omega}=\R Z$. Since the restriction is invariant under the central subgroup $C=\exp(\R Z)$ and vanishes on its tangent direction, it descends to a left-invariant form $\overline\omega$ on $\overline H=H/C$. This form is nondegenerate by the kernel computation and closed by pullback. The quotient is simply connected (use the homotopy exact sequence, as $C\simeq\R$), nilpotent and of dimension $2n-2$. This is the symplectic reduction step for invariant forms; see also \cite{MedinaRevoy,Medina}.

Choose $Y_0\in\mathfrak g$ with $\alpha(Y_0)=1$ and a linear complement $\mathfrak m$ to $\R Z$ in $\mathfrak h$. There is a global section $\sigma:\overline H\to H$ of the quotient map: in exponential coordinates lift each Lie algebra element uniquely to $\mathfrak m$ and exponentiate. The map
\begin{equation}\label{eq:productcoord}
 \Psi(t,y,s)=\exp(tY_0)\sigma(y)\exp(sZ)
\end{equation}
is a diffeomorphism $\R\times\overline H\times\R\to G$. In fact recover $t$ from the quotient homomorphism $G\to G/H\simeq\R$; after left multiplication by $\exp(-tY_0)$ recover $y$ from the quotient $H\to\overline H$, and then recover the unique central factor $\exp(sZ)$. All these operations and their inverses are polynomial in exponential coordinates, by the BCH formula and the linear Lie algebra decompositions.

Put $\Omega=\Psi^*\widetilde\omega$. Translation of $t$ corresponds to left translation by $\exp(t_0Y_0)$; translation of $s$ likewise corresponds to left translation, by centrality. Thus the coefficients of $\Omega$ are independent of $t$ and $s$. Its restriction to the $y$-directions is $\overline\omega$, since $\sigma$ is a section of the symplectic reduction map and translations preserve the form. Also $\iota_{\partial_s}\Omega=\Psi^*\alpha=dt$, as $\alpha$ is the pullback of the invariant one-form on $G/H$ with coordinate $t$. Therefore
\begin{equation}\label{eq:nilform}
 \Omega=\overline\omega+ds\wedge dt+dt\wedge\eta(y)
\end{equation}
for a one-form $\eta$ on $\overline H$. Its coefficients are polynomial in exponential coordinates: the coefficients of the left Maurer--Cartan form are obtained by differentiating the polynomial group law, and the coordinate change \eqref{eq:productcoord} is polynomial. Taking the exterior derivative of \eqref{eq:nilform} and using closedness gives $d\eta=0$. Identify $\overline H$ with its Lie algebra by exponential coordinates $y$. The Poincar\'e homotopy formula yields the polynomial primitive
\[
 P(y)=\int_0^1\eta_{ry}(y)\dd r,
 \qquad dP=\eta.
\]
Indeed, in coordinates $\eta=\sum_i\eta_i\dd y_i$, closedness gives $\partial_k\eta_i=\partial_i\eta_k$, so
\[
 \partial_kP(y)=\int_0^1\left(\eta_k(ry)+r\sum_i y_i\partial_i\eta_k(ry)\right)\dd r
 =\int_0^1\frac{d}{dr}(r\eta_k(ry))\dd r=\eta_k(y).
\]
With $s'=s-P(y)$ we have $ds=ds'+\eta$; substituting into \eqref{eq:nilform} cancels the mixed terms and yields $\Omega=\overline\omega+ds'\wedge dt$. Apply the induction hypothesis to $\overline H$ and adjoin the canonical pair $(s',t)$. This constructs $\Phi$ and its polynomial inverse.

It remains to find the exhaustion function with bounded gradient. Let $\mathfrak g_1=\mathfrak g$, $\mathfrak g_{k+1}=[\mathfrak g,\mathfrak g_k]$ be the lower central series. Choose a basis $E_1,\ldots,E_{2n}$ adapted to it: a vector of weight $w_i$ lies in $\mathfrak g_{w_i}\setminus\mathfrak g_{w_i+1}$, and the vectors of weight $k$ give a basis modulo $\mathfrak g_{k+1}$. Use exponential coordinates $y=(y_i)$ associated with this basis. Let $d$ be a positive common multiple of the $w_i$ and define
\begin{equation}\label{eq:rho}
 \rho(y)=\left(1+\sum_{i=1}^{2n} y_i^{2d/w_i}\right)^{1/(2d)}.
\end{equation}
All the powers inside the parentheses are positive even integers, so $\rho$ is smooth, with $\rho\ge1$ and $\rho(e)=1$. The bound $|y_i|\le\rho^{w_i}$ shows properness and, by polynomiality of $\Phi$, the asserted polynomial growth of $|\Phi|$. Differentiation of \eqref{eq:rho} gives
\[
 \left|\frac{\partial\rho}{\partial y_i}\right|
 =\frac1{w_i}\rho^{1-2d}|y_i|^{2d/w_i-1}
 \le C\rho^{1-w_i}.
\]
Let $X_j$ be the left-invariant vector field corresponding to $E_j$. Differentiating the BCH formula for $\exp(\sum_i y_iE_i)\exp(tE_j)$ at $t=0$ expresses $X_jy_i$ as a polynomial. Each monomial comes from a bracket containing one $E_j$ and other inputs from $\sum_k y_k E_k$ (including the linear $E_j$ term). The relation $[\mathfrak g_a,\mathfrak g_b]\subset\mathfrak g_{a+b}$ implies that a monomial can contribute to the $E_i$-coordinate only if the sum of its $y$-factor weights is at most $w_i-w_j$. Thus $X_jy_i=0$ for $w_i<w_j$, while for $w_i\ge w_j$,
\[
 |X_jy_i|\le C\rho^{w_i-w_j}.
\]
The chain rule gives $|X_j\rho|\le\sum_{w_i\ge w_j}C\rho^{1-w_i}\rho^{w_i-w_j}\le C\rho^{1-w_j}\le C$. Endow $G$ with the left-invariant metric making the $X_j$ orthonormal. It descends to the compact left quotient $\Gamma\backslash G$; there it is uniformly equivalent to the given metric, and their lifts are uniformly equivalent on $G$. Hence $|d\rho|_{\widetilde g}$ is uniformly bounded. This proves \eqref{eq:nilgrowth}.
\end{proof}

\begin{proof}[Proof of Theorem~\ref{thm:D}]
Apply Lemma~\ref{lem:nilcoords} with the invariant lifted symplectic form and the lift of $g_J$. Take $x_0=e$ and $b_R=2C_1(4R)^m+1$. Then $\Phi(\{\rho<4R\})\subset B(b_R)$ and $\log b_R=O(\log R)=o(R)$. The restriction of $\Phi$ gives the embeddings \eqref{eq:embeddinghyp}, so Proposition~\ref{prop:embeddingcriterion} yields a nonconstant entire $J$-holomorphic map into $X$.

In addition, the construction supplies compact genus-zero pseudoholomorphic surfaces whose boundary length is negligible relative to area. Indeed $a_R(R)\le\pi b_R^2=O(R^{2m})$, while $a_R(s_0)\ge c>0$. By \eqref{eq:ratioint} one may choose regular levels $s_R\in(s_0,R)$ satisfying
\[
 \frac{\ell_R(s_R)}{a_R(s_R)}=O\left(\frac{\log R}{R}\right).
\]
\end{proof}

\begin{corollary}\label{cor:nil4}
Let $T^2\hookrightarrow M\to T^2$ be a torus bundle of geometric type $\mathrm{Nil}^4$, and suppose the symplectic form $\omega$ lifts to a left-invariant form on the three-step nilpotent model group $\mathrm{Nil}^4$. Then every smooth $\omega$-tame almost complex structure on $M$ admits a nonconstant pseudoholomorphic entire curve.
\end{corollary}
\begin{proof}
The symplectic form orients $M$. The classification of orientable torus bundles over $T^2$ (see \cite[Section 2]{BFV}) gives a finite cover of $M$ of the form $\Gamma'\backslash\mathrm{Nil}^4$ for a cocompact lattice $\Gamma'$. The pulled-back symplectic form has invariant lift, and the lifted almost complex structure is tame. Theorem~\ref{thm:D} supplies the entire curve on this cover. Composing with the covering projection preserves pseudoholomorphicity and nonconstancy, since the covering is a local diffeomorphism.
\end{proof}

In particular, this proves the $\mathrm{Nil}^4$ assertion of Nguyen \cite[Conjecture 20]{Nguyen} under the stated invariance hypothesis, and the conclusion of Theorem~\ref{thm:D} gives the corresponding existence result for invariant symplectic forms on general compact nilmanifolds as in Cattalani's question.

\subsection*{Declaration on the use of AI assistance}
ChatGPT assisted with the exploration and assessment of proof ideas, the drafting and revision of the manuscript, and the review of its mathematical exposition. In particular, it proposed and helped develop the substantial simplification of the proof of Theorem~\ref{thm:compactness} by establishing weak closure of the first-order zero-defect equations before analyzing energy concentration, thereby eliminating an auxiliary smooth approximation sequence. It also assisted with literature searches, checking bibliographic details and locating relevant results, and clarifying the relationship of the present work to earlier research. The authors take full responsibility for the mathematical results, all proofs, and the final content of the paper.

\end{document}